\documentclass[11pt,reqno]{amsart}
\usepackage{amssymb,stmaryrd,mathrsfs,hyperref}
\theoremstyle{plain}
\newtheorem{theorem}{Theorem}[section]
\newtheorem{proposition}[theorem]{Proposition}
\newtheorem{corollary}[theorem]{Corollary}
\newtheorem{lemma}[theorem]{Lemma}
\theoremstyle{definition}
\newtheorem{example}[theorem]{Example}
\newtheorem{definition}[theorem]{Definition}
\numberwithin{equation}{section}
\DeclareMathOperator{\Span}{span}
\DeclareMathOperator{\ran}{ran}
\newcommand{\sot}{{\it sot}}
\DeclareMathOperator{\Dim}{{\rm dim}\,}
\DeclareMathOperator{\Ker}{{\rm ker}}
\DeclareMathOperator{\Refl}{Ref}
\DeclareMathOperator{\Tr}{{\rm tr}}
\newcommand{\Rkone}{\operatorname{Rk_1}}
\DeclareMathOperator{\Alg}{Alg}
\DeclareMathOperator{\Mod}{Mod}
\DeclareMathOperator{\Op}{Op}
\DeclareMathOperator{\Map}{Map}
\DeclareMathOperator{\Lat}{Lat}

\newcommand{\fC}{\mathfrak{C}}
\newcommand{\fF}{\mathfrak{F}}
\newcommand{\fL}{\mathfrak{L}}
\newcommand{\fM}{\mathfrak{M}}
\newcommand{\fN}{\mathfrak{N}}
\newcommand{\fR}{\mathfrak{R}}
\newcommand{\pA}{\mathcal{A}}
\newcommand{\pB}{\mathcal{B}}
\newcommand{\pC}{\mathcal{C}}
\newcommand{\pE}{\mathcal{E}}
\newcommand{\pF}{\mathcal{F}}
\newcommand{\pJ}{\mathcal{J}}
\newcommand{\pK}{\mathcal{K}}
\newcommand{\pL}{\mathcal{L}}
\newcommand{\pR}{\mathcal{R}}
\newcommand{\pS}{\mathcal{S}}
\newcommand{\pT}{\mathcal{T}}
\newcommand{\pV}{\mathcal{V}}
\newcommand{\eH}{\mathscr{H}}
\newcommand{\eK}{\mathscr{K}}
\newcommand{\eL}{\mathscr{L}}
\newcommand{\eM}{\mathscr{M}}
\newcommand{\eN}{\mathscr{N}}
\newcommand{\eP}{\mathscr{P}}
\newcommand{\eU}{\mathscr{U}}
\newcommand{\eV}{\mathscr{V}}
\newcommand{\eX}{\mathscr{X}}
\newcommand{\eW}{\mathscr{W}}
\newcommand{\eY}{\mathscr{Y}}
\newcommand{\bC}{\mathbb{C}}
\newcommand{\bN}{\mathbb{N}}
\begin{document}

\title[Subspace systems of reflexive spaces of operators]{Subspace systems of reflexive spaces of operators}
\author[J. Bra\v{c}i\v{c}]{Janko Bra\v{c}i\v{c}}
\address{Faculty of Natural Sciences and Engineering, University of Ljubljana, A\v{s}ker\v{c}eva c. 12, SI-1000 Ljubljana, Slovenia}
\email{janko.bracic@ntf.uni-lj.si}
\author[A. Gomes]{Apolo Gomes}
\address{Instituto Superior T\'{e}cnico, Universidade de Lisboa,
Av. Rovisco Pais 1, 1049-001 Lisbon, Portugal}
\email{apolo.sandinha@tecnico.ulisboa.pt}

\author[L. Oliveira]{Lina Oliveira}\address{Centro de An\'{a}lise Matem\'{a}tica, Geometria e Sistemas Din\^{a}micos, Departamento de Matem\'{a}tica, Instituto Superior T\'{e}cnico, Universidade de Lisboa,
Av. Rovisco Pais 1, 1049-001 Lisbon, Portugal}
\email{lina.oliveira@tecnico.ulisboa.pt}
\begin{abstract}
A subspace system is a pair $(\fM,\phi)$, where $\fM$ is a non-empty family of closed subspaces of a Banach space $\eX$ and $\phi$ 
maps $\fM$ into the closed subspaces of a Banach space $\eY$. The operators $T\colon\eX\to\eY$ such that 
$T\eM\subseteq\phi(\eM)$ for all $\eM\in\fM$ form a reflexive space, and every reflexive space of operators arises in this way. We 
prove that every reflexive space is determined by exactly one regular subspace system, which is obtained from a Galois connection 
between image and preimage hulls. With it, we characterize the reflexive spaces which are algebras and describe the reflexive 
one-sided ideals of an algebra. We also characterize the rank-one operators of a reflexive space, extending results of Ringrose and 
Longstaff. If a reflexive space is the reflexive cover of its rank-one operators, then its regular subspace system is strongly reflexive. 
In addition, we characterize the operators of rank $n$ in a reflexive space which are sums of $n$ rank-one operators from the space.
\end{abstract}
\maketitle
\section{Introduction} \label{sec:introduction}

Let $\eX$ be a complex Banach space and let $\pB(\eX)$ be the algebra of all bounded linear operators on $\eX$. Denote by $\fC(\eX)$
the family of all closed subspaces of $\eX$. A unital subalgebra $\pA\subseteq\pB(\eX)$ is {\em reflexive} if it can be recovered from 
the family of its invariant closed subspaces. More precisely, for a non-empty set $\pT\subseteq\pB(\eX)$, let $\Lat(\pT)$ be the family 
of all closed subspaces which are invariant for every $T\in\pT$, and for a non-empty family $\fF\subseteq\fC(\eX)$, let 
$\Alg(\fF)=\{ T\in \pB(\eX);\;T\eM\subseteq \eM\;\text{for all}\; \eM\in \fF\}$. It is easy to see that this is a \sot-closed subalgebra of 
$\pB(\eX)$ containing the identity operator $I$. A subalgebra $\pA\subseteq\pB(\eX)$ is reflexive if $\pA=\Alg\Lat(\pA)$.
Following Loginov and Shulman \cite{LS}, reflexivity can be extended to linear manifolds of operators. Let $\eY$ be a complex Banach 
space and let $\pB(\eX,\eY)$ be the Banach space of operators from $\eX$ to $\eY$. The {\em reflexive cover} of a non-empty set
$\pS\subseteq\pB(\eX,\eY)$ is 
$$\Refl(\pS)=\{T\in\pB(\eX,\eY);\; Tx\in[\pS x]\;\text{for all}\; x\in\eX\},$$
where $[\pS x]$ denotes the closed linear span of the orbit $\pS x$. Hence, an operator $T\in\pB(\eX,\eY)$ belongs to $\Refl(\pS)$ if 
and only if for every $x\in\eX$ and every $\varepsilon>0$ there exists an operator $S_{x,\varepsilon}$ in the linear span of $\pS$ such 
that $\|Tx-S_{x,\varepsilon}x\|<\varepsilon$. It follows that $\Refl(\pS)$ is a \sot-closed subspace of $\pB(\eX,\eY)$ containing $\pS$.
A linear manifold $\pS\subseteq\pB(\eX,\eY)$ is said to be \emph{reflexive} if $\pS=\Refl(\pS)$. In particular, reflexive spaces are 
\sot-closed. The reflexive cover of a unital algebra $\pA$ is $\Alg\Lat(\pA)$. See \cite{Had, LS, BDZ} for more details.

In the Hilbert space setting, the reflexive spaces of operators have been described by Erdos \cite{Erd} by means of subspace maps. With 
a mapping $\varphi$ between the lattices $\eP_1$ and $\eP_2$ of orthogonal projections on Hilbert spaces $\eH_1$ and $\eH_2$, 
respectively, he associates the space
$$\Op\varphi=\{A\in\pB(\eH_1,\eH_2);\; \big(I-\varphi(P)\big)AP=0\;\text{for all}\; P\in\eP_1\}$$
and, dually, with a set $\pA\subseteq\pB(\eH_1,\eH_2)$ a map $\Map\pA$. The prototype of such a description is the theorem of Erdos 
and Power \cite{EP}, which parametrizes the weakly closed bimodules of a nest algebra by the order homomorphisms of the nest 
(see also \cite{CFO}). 
Duarte and Oliveira \cite{DO} extended this theorem to nest algebras on Banach spaces. In \cite{BO}, reflexive spaces of Hilbert space 
operators are characterized by order-preserving maps on bilattices, which extends the characterization of Erdos and Power. 
Further developments in this direction concern general lattice-theoretic frameworks for reflexivity \cite{Had}, masa-bimodules and 
operator synthesis \cite{Kat, ST}, kernel maps \cite{MO}, and bilattices \cite{ST, KG, BO}. 

In this paper, we work with operators between Banach spaces. Since a closed subspace of a Banach space need not be complemented, 
the equation $\big(I-\varphi(P)\big)AP=0$, which determines the space of operators $\Op\varphi$, cannot be used in this setting, 
whereas the inclusion $T\eM\subseteq\phi(\eM)$ can. It leads to the notion which is the subject of the paper. 

A {\em subspace system} is a pair $(\fM,\phi)$, where $\fM$ is a non-empty family of closed subspaces of $\eX$ and $\phi$ is a 
mapping which assigns to every $\eM\in\fM$ a closed subspace $\phi(\eM)$ of $\eY$. The associated space of operators is
$$\Mod(\fM,\phi)=\{T\in\pB(\eX,\eY);\; T\eM\subseteq\phi(\eM)\;\text{for all}\;\eM\in\fM\}.$$
It turns out that $\Mod(\fM,\phi)$ is always a reflexive space and that, on the other hand, every reflexive space is of this form 
(Proposition~\ref{prop:set-determined-by-subspace-system} and Theorem~\ref{thm:reflexive-space}). A given reflexive space is 
described by many different subspace systems, and our main goal is to distinguish a canonical one among them. This is achieved by 
two conditions, {\em saturation} and {\em tightness}, which define the {\em regular} subspace systems. Each reflexive space is the space 
of operators of exactly one regular subspace system (Theorem~\ref{thm:unique-regular-ss}). The regular subspace system is the main 
tool of the paper. We use it to characterize the reflexive spaces which are algebras and to describe the reflexive one-sided ideals of an 
algebra (Section~\ref{sec:algebras}). For self-adjoint algebras of Hilbert space operators, we obtain an explicit description of these
ideals. In Section~\ref{sec:rank-one-operators}, the regular subspace system is used to describe the rank-one operators of a
reflexive space, to decide when a reflexive space is determined by its rank-one operators, and to characterize the operators
of rank $n$ which are sums of $n$ rank-one operators from the space.

We close the section by introducing the necessary notions and notation. Throughout this paper, we assume that $\eX$ is a complex 
Banach space.
A {\em subspace} of $\eX$ means a closed linear subspace. A non-empty subset of $\eX$ that 
is closed under linear operations will be called a {\em linear manifold}. For a non-empty subset $\eU\subseteq\eX$, let $\overline{\eU}$ 
be its closure and let $[\eU]$ be its closed linear span. In particular, $[0]=\{ 0\}$ and, for $x\ne 0$, 
$[x]=\{ \lambda x;\; \lambda \in \bC\}$ is the one-dimensional subspace spanned by $x$.

The dual space of $\eX$ is denoted by $\eX^*$ and the pairing between $\eX$ and $\eX^*$ is given by $\langle x,\xi\rangle=\xi(x)$, 
for all $x\in\eX$ and $\xi\in\eX^*$. For a non-empty set $\eU\subseteq \eX$, let 
$\eU^\perp=\{ \xi\in\eX^*;\; \langle x,\xi\rangle=0,\;\text{for all}\; x\in \eU\}$ be the {\em annihilator} of $\eU$.

For an operator $T\in\pB(\eX,\eY)$, let $\Ker(T)$ denote the kernel of $T$ and let $\ran(T)$ be the range of $T$. For $e\in\eY$ and 
$\xi\in\eX^*$, we define a mapping $e\otimes\xi\colon\eX\to\eY$ by $(e\otimes\xi)x=\langle x,\xi\rangle e$. This is a bounded linear 
operator with range $\ran(e\otimes\xi)=[e]$, if $\xi\ne 0$, and kernel $\Ker(e\otimes\xi)=\Ker(\xi)$, if $e\ne 0$. Hence, if $e\ne 0$ and 
$\xi\ne 0$, then $e\otimes\xi$ is a rank-one operator in $\pB(\eX,\eY)$.

The meet and the join of subspaces $\eM,\eN\in\fC(\eX)$ are defined by $\eM\wedge\eN=\eM\cap\eN$ and 
$\eM\vee\eN=\overline{\eM+\eN}$. The family $\fC(\eX)$ is a complete lattice for these two operations, that is, it is closed
under forming meets and joins of arbitrary families of subspaces. By convention, $\bigvee\emptyset=\{0\}$ and 
$\bigwedge\emptyset=\eX$. A {\em subspace lattice} is a family $\fL\subseteq\fC(\eX)$ which contains $\bigwedge_{j\in J}\eM_j$ and 
$\bigvee_{j\in J}\eM_j$ for every family $\{\eM_j;\; j\in J\}\subseteq\fL$. In particular, $\{0\},\eX\in\fL$. A subspace lattice 
$\fL\subseteq\fC(\eX)$ is reflexive if $\fL=\Lat\Alg(\fL)$. See \cite{Lon1, ST, Bra} for reflexivity of subspace lattices.

\section{Subspace systems} \label{sec:subspace-system}

In this section, we introduce subspace systems and regular subspace systems. We show that every reflexive space of
operators is determined by a subspace system, and that regular subspace systems generalize reflexive subspace lattices.

\begin{definition} \label{def:subspace-system}
A {\em subspace system} is a pair $(\fM,\phi)$, where $\fM$ is a non-empty family of subspaces of $\eX$, and $\phi$ is a mapping that 
assigns to each subspace in $\fM$ a subspace of $\eY$, that is, $\fM\subseteq \fC(\eX)$ and $\phi\colon\fM\to \fC(\eY)$. 
\end{definition}

To a subspace system $(\fM,\phi)$ we associate a space of operators:
$$\Mod(\fM,\phi)=\{ S\in\pB(\eX,\eY);\; S\eM\subseteq \phi(\eM)\;\;\text{for all}\; \eM\in \fM\}. $$
Note that, if $\eX=\eY$ and $\phi$ is the identity mapping $\iota$ on $\fM$, then $\Mod(\fM,\iota)=\Alg(\fM)$.

\begin{proposition} \label{prop:set-determined-by-subspace-system}
Let $(\fM,\phi)$ be a subspace system. Then $\Mod(\fM,\phi)\subseteq\pB(\eX,\eY)$ is a reflexive space and an
$\Alg(\phi(\fM))$-$\Alg(\fM)$-bimodule.
\end{proposition}

\begin{proof}
Clearly, $\Mod(\fM,\phi)$ is a linear manifold. Let $T\in \Refl\bigl(\Mod(\fM,\phi)\bigr)$ and $\eM\in\fM$. Since
$[\Mod(\fM,\phi)x]\subseteq \phi(\eM)$ for $x\in\eM$, we have $Tx\in\phi(\eM)$ for $x\in\eM$, that is,
$T\in\Mod(\fM,\phi)$. If $A\in\Alg(\phi(\fM))$, $B\in \Alg(\fM)$, and $T\in \Mod(\fM,\phi)$, then
$ ATB\eM\subseteq AT\eM\subseteq A\phi(\eM)\subseteq \phi(\eM)$ for all $\eM\in\fM$.
\end{proof}

\begin{theorem} \label{thm:reflexive-space}
A linear manifold $\pS\subseteq\pB(\eX,\eY)$ is reflexive if and only if there exists a subspace system $(\fM,\phi)$ such that 
$\pS=\Mod(\fM,\phi)$.
\end{theorem}

\begin{proof}
Assume that $\pS$ is reflexive. Let $\fM=\{[x];\; x\in\eX,\; x\ne 0\}$ and $\phi([x])=[\pS x]$. The mapping $\phi$ is well defined since
$\pS$ is linear and $[\pS x]$ depends only on $[x]$. By the definition of $\fM$ and $\phi$, we have $\pS\subseteq\Mod(\fM,\phi)$. 
On the other hand, if $T\in\Mod(\fM,\phi)$, then $Tx\in[\pS x]$ for all $x\in\eX$, that is, $T\in\Refl(\pS)=\pS$. The opposite implication 
holds by Proposition~\ref{prop:set-determined-by-subspace-system}.
\end{proof}

The subspace system $(\fM,\phi)$ such that $\pS=\Mod(\fM,\phi)$ is not unique. For instance, in the proof of 
Theorem~\ref{thm:reflexive-space} one may also take $\fM=\fC(\eX)$ and the mapping $\eM\mapsto[\pS\eM]$, where $\pS\eM$ is 
the linear span of all vectors $Sx$ such that $S\in\pS$ and $x\in\eM$. For Hilbert spaces, this mapping is $\Map\pS$ of Erdos 
\cite[\S2]{Erd}. We aim to single out a canonical subspace system that determines a reflexive space of operators.

If $A\in\pB(\eX)$ is invertible, then the mapping $\theta_A\colon \eM\mapsto A\eM$ is an automorphism of the lattice $\fC(\eX)$ and 
its inverse is $(\theta_A)^{-1}=\theta_{A^{-1}}$. Subspace systems $(\fM,\phi)$ and $(\fN,\psi)$, where $\fM,\fN\subseteq\fC(\eX)$ and 
$\phi,\psi$ map into $\fC(\eY)$, are {\em equivalent} if there exist invertible operators $A\in\pB(\eX)$ and $B\in\pB(\eY)$ such that
\begin{equation} \label{eq24}
\fN=\theta_A(\fM)\qquad\text{and}\qquad\psi\theta_A=\theta_B\phi.
\end{equation}
If this holds, then we write $(\fM,\phi)\cong(\fN,\psi)$ and say that the equivalence is {\em implemented} by $(A, B)$. It is easy to
see that ``$\,\cong$'' is an equivalence relation.

Two reflexive spaces $\pS,\pT\subseteq\pB(\eX,\eY)$ are {\em similar} if there exist invertible operators $A\in\pB(\eX)$ and
$B\in\pB(\eY)$ such that $B\pS=\pT A$.

\begin{proposition} \label{prop:equivalent-ss-similar-spaces}
If $(\fM,\phi)$ and $(\fN,\psi)$ are equivalent subspace systems, then the reflexive spaces $\Mod(\fN,\psi)$ and $\Mod(\fM,\phi)$ are 
similar. More precisely, if the equivalence is implemented by a pair $(A, B)$, then $\Mod(\fN,\psi)=B\Mod(\fM,\phi)A^{-1}$.
\end{proposition}

\begin{proof}
If $T\in\Mod(\fM,\phi)$ and $\eN\in\fN$, then $A^{-1}\eN\in\fM$ and $BTA^{-1}\eN\subseteq B\phi(A^{-1}\eN)=\psi(\eN)$, by 
\eqref{eq24}. Hence, $B\Mod(\fM,\phi)A^{-1}\subseteq\Mod(\fN,\psi)$.
The reverse inclusion follows by symmetry, since $(A^{-1},B^{-1})$ implements $(\fN,\psi)\cong(\fM,\phi)$.
\end{proof}

For an arbitrary operator $S\in\pB(\eX,\eY)$ and a non-empty set $\eU\subseteq\eY$, let $S^{-1}(\eU)$ be the preimage of $\eU$ 
under $S$, that is, the subset $\{x\in\eX;\; Sx\in\eU\}$ of $\eX$.

\begin{definition} \label{def:regular-subspace-system}
A subspace system $(\fM,\phi)$ is {\em regular} if the following two conditions are satisfied:
\begin{enumerate}
\item[(R1)] {\em (Saturation)} A subspace $\eK\in\fC(\eX)$ belongs to $\fM$ if and only if
$$\eK=\bigwedge\left\{S^{-1}\left(\bigvee\{T\eK;\;T\in\Mod(\fM,\phi)\}\right);\;
S\in\Mod(\fM,\phi)\right\}.$$
\item[(R2)] {\em (Tightness)} $\phi(\eM)=\bigvee\{T\eM;\;T\in\Mod(\fM,\phi)\}$, for every $\eM\in\fM$.
\end{enumerate}
\end{definition}

We can write conditions (R1) and (R2) in a shorter form. For this purpose and later use, we introduce the following notions.

\begin{definition} \label{def:image-preimage-hull}
Let $\pS\subseteq\pB(\eX,\eY)$ be a linear manifold.

(i) The \emph{image hull} of a subspace $\eK\in \fC(\eX)$ under $\pS$ is the subspace
\begin{equation} \label{eq:image-hull}
\eK^{\vee}=\bigvee\{S\eK;\;S\in \pS\}\in\fC(\eY).
\end{equation}

(ii) The \emph{preimage hull} of a subspace $\eL\in \fC(\eY)$ under $\pS$ is the subspace
\begin{equation} \label{eq:preimage-hull}
\eL^{\wedge}=\bigwedge\{S^{-1}(\eL);\;S\in \pS\}\in\fC(\eX).
\end{equation}
\end{definition}

Note that $S^{-1}(\eL)$ is a subspace of $\eX$ for every $S\in\pB(\eX,\eY)$ and every $\eL\in\fC(\eY)$, because $S$ is
continuous and linear. It is clear that $\eK^{\vee}$ is the closure of the linear manifold
$\{S_1x_1+\cdots+S_kx_k;\; k\in\bN,\; S_j\in\pS,\; x_j\in\eK\}$ and that
$\eL^{\wedge}=\{x\in\eX;\; Sx\in\eL\;\text{for all}\; S\in\pS\}$.

Let $(\fM,\phi)$ be a subspace system and let the hulls be taken under $\Mod(\fM,\phi)$. Then the right-hand side of the
equality in (R1) is $\eK^{\vee\wedge}=(\eK^{\vee})^{\wedge}$, and the right-hand side of the equality in (R2) is $\eM^{\vee}$.
Hence, $(\fM,\phi)$ is regular if and only if
\begin{equation} \label{eq:regular-short}
\fM=\{\eK\in\fC(\eX);\;\eK=\eK^{\vee\wedge}\}\qquad\text{and}\qquad \phi(\eM)=\eM^{\vee}\quad\text{for every}\;\eM\in\fM.
\end{equation}

The next proposition shows that regular subspace systems are a generalization of reflexive subspace lattices.

\begin{proposition} \label{prop:subspace-lattice-regular}
Let $\fL\subseteq\fC(\eX)$ be a subspace lattice and let $\iota\colon\fL\to\fL$ be the identity map. The subspace system
$(\fL,\iota)$ is regular if and only if $\fL$ is reflexive.
\end{proposition}

\begin{proof}
Let $\pA=\Mod(\fL,\iota)=\Alg(\fL)$ and let the hulls be taken under $\pA$.

We claim that for $\eK\in\fC(\eX)$ the image hull $\eK^{\vee}$ is the smallest subspace in $\Lat(\pA)$ which contains $\eK$. It is 
obvious that $\eK\subseteq\eK^{\vee}$ since $I\in\pA$. Let $A\in\pA$. If $T\in\pA$, then $AT\in\pA$, because $\pA$ is an algebra, 
and therefore $A(T\eK)=(AT)\eK\subseteq\eK^{\vee}$. Since $A$ is linear and continuous, it follows that 
$A\eK^{\vee}\subseteq\eK^{\vee}$. Hence, $\eK^{\vee}\in\Lat(\pA)$. If a subspace $\eN\in\Lat(\pA)$ contains $\eK$, then 
$T\eK\subseteq T\eN\subseteq\eN$ for every $T\in\pA$, and therefore $\eK^{\vee}\subseteq\eN$. This proves the claim. In particular, 
$\eN^{\vee}=\eN$ for every $\eN\in\Lat(\pA)$.

If $\eN\in\Lat(\pA)$, then $S\eN\subseteq\eN$, and therefore $\eN\subseteq S^{-1}(\eN)$, for every $S\in\pA$. Hence,
$\eN\subseteq\eN^{\wedge}$. On the other hand, $\eN^{\wedge}\subseteq \eN$ since $I\in\pA$. Thus, $\eN^{\wedge}=\eN$.

By the previous two paragraphs, $\eK^{\vee\wedge}=\eK^{\vee}$ for every $\eK\in\fC(\eX)$. It follows that $\eK=\eK^{\vee\wedge}$ if
and only if $\eK=\eK^{\vee}$, that is, if and only if $\eK\in\Lat(\pA)$. Moreover, $\eM^{\vee}=\eM=\iota(\eM)$ for every $\eM\in\fL$, 
because $\fL\subseteq\Lat(\pA)$. By \eqref{eq:regular-short}, $(\fL,\iota)$ is regular if and only if $\fL=\Lat(\pA)=\Lat\Alg(\fL)$, that is, 
if and only if $\fL$ is reflexive.
\end{proof}

\section{The regular subspace system of a reflexive space} \label{sec:regular-subspace-system-reflexive-space}

Throughout this section, let $\pS\subseteq\pB(\eX,\eY)$ be a reflexive space. The image and preimage hulls are taken
under $\pS$. We will show that there exists a unique regular subspace system $(\fR_\pS,\phi_\pS)$ such that
$\pS=\Mod(\fR_\pS,\phi_\pS)$. We associate to $\pS$ the following two sets of operators:
\begin{equation} \label{eq:right-algebra}
\pR_\pS=\{ A\in\pB(\eX);\; SA\in \pS\;\text{for all}\; S\in \pS\}
\end{equation}
and
\begin{equation} \label{eq:left-algebra}
\pL_\pS=\{ B\in\pB(\eY);\; BS\in \pS\;\text{for all}\; S\in \pS\}.
\end{equation}

\begin{proposition} \label{prop:right-left-algebras}
The sets $\pR_\pS\subseteq\pB(\eX)$ and $\pL_\pS\subseteq\pB(\eY)$ are unital reflexive algebras. The algebra $\pR_\pS$
is the largest subalgebra of $\pB(\eX)$ such that $\pS$ is a right module over it, and $\pL_\pS$ is the largest
subalgebra of $\pB(\eY)$ such that $\pS$ is a left module over it.
\end{proposition}

\begin{proof}
Clearly, $\pR_\pS$ and $\pL_\pS$ are algebras which contain the identity operators. The assertions about the
modules follow from the definitions \eqref{eq:right-algebra} and \eqref{eq:left-algebra}.

If $T\in \Refl(\pR_\pS)$, then, for every $x\in\eX$ and $\varepsilon>0$, there exists $A\in\pR_\pS$ such that $\|Tx-Ax\|<\varepsilon$. 
Let $S\in\pS$ be arbitrary. Then $SA\in\pS$ and $\|STx-(SA)x\|\le\|S\|\varepsilon$. Hence, $ST\in\Refl(\pS)=\pS$, which gives,
by the definition of $\pR_\pS$, that $T\in\pR_\pS$. Thus, $\pR_\pS$ is reflexive. 
The reflexivity of $\pL_\pS$ is proved similarly.
\end{proof}

Assertion (iii) of the following proposition says that the pair of mappings $\cdot^{\vee}$ and $\cdot^{\wedge}$ is a
monotone Galois connection between $\fC(\eX)$ and $\fC(\eY)$ (see, for instance, \cite[Chapter~7]{DP}). The other
assertions are, essentially, standard consequences of this fact, but we include the short proofs.

\begin{proposition} \label{prop:hulls}
Let $\eK\in\fC(\eX)$ and $\eL\in\fC(\eY)$.

{\rm (i)} The image hull $\eK^{\vee}$ belongs to $\Lat(\pL_\pS)$, and it is the smallest subspace of $\eY$ which contains $S\eK$ for
every $S\in\pS$. Moreover, $\eK^{\vee}=\bigvee\{\overline{S\eK};\;S\in\pS\}$. In particular, $\{0\}^{\vee}=\{0\}$.
On the other hand, the preimage hull $\eL^{\wedge}$ belongs to $\Lat(\pR_\pS)$, 
and it is the largest subspace $\eW$ of $\eX$ such that $S\eW\subseteq\eL$ for every $S\in\pS$. In particular, $\eY^{\wedge}=\eX$.

{\rm (ii)} The mappings $\cdot^{\vee}\colon\fC(\eX)\to\fC(\eY)$ and $\cdot^{\wedge}\colon\fC(\eY)\to\fC(\eX)$ preserve
the ordering. For arbitrary non-empty families $\{\eK_j;\;j\in J\}\subseteq \fC(\eX)$ and
$\{\eL_j;\;j\in J\}\subseteq \fC(\eY)$,
\begin{equation} \label{eq:join-meet-image-hull}
\big(\bigvee\limits_{j\in J}\eK_j\big)^{\vee}=\bigvee\limits_{j\in J}\eK_{j}^{\vee} \qquad\text{and}\qquad
\big(\bigwedge\limits_{j\in J}\eK_j\big)^{\vee}\subseteq\bigwedge\limits_{j\in J}\eK_{j}^{\vee},
\end{equation}
\begin{equation} \label{eq:join-meet-preimage-hull}
\big(\bigvee\limits_{j\in J}\eL_j\big)^{\wedge}\supseteq \bigvee\limits_{j\in J}\eL_{j}^{\wedge}
\qquad\text{and}\qquad
\big(\bigwedge\limits_{j\in J}\eL_j\big)^{\wedge}=\bigwedge\limits_{j\in J}\eL_{j}^{\wedge}.
\end{equation}

{\rm (iii)} The image and preimage hulls are related by the equivalence
\begin{equation} \label{eq:image-preimage-inclusions}
\eK\subseteq \eL^{\wedge}\quad\iff\quad \eK^{\vee}\subseteq\eL.
\end{equation}

{\rm (iv)} The subspace $\eK$ is contained in $\eK^{\vee\wedge}$, and $\eL$ contains $\eL^{\wedge\vee}$, that is,
\begin{equation} \label{eq:imagepreimage-preimageimage}
\eK\subseteq\eK^{\vee\wedge}\qquad\text{and}\qquad\eL^{\wedge\vee}\subseteq\eL.
\end{equation}
Consequently,
\begin{equation} \label{eq:idempotent}
\eK^{\vee}=\big(\eK^{\vee\wedge}\big)^{\vee}=\big(\eK^{\vee}\big)^{\wedge\vee}
\qquad\text{and}\qquad
\eL^{\wedge}=\big(\eL^{\wedge\vee}\big)^{\wedge}=\big(\eL^{\wedge}\big)^{\vee\wedge}.
\end{equation}
\end{proposition}

\begin{proof}
(i) If $B\in\pL_\pS$, then $BS\in\pS$ for every $S\in\pS$. Since $B$ is linear and continuous,
$$B\eK^{\vee}\subseteq\bigvee\{ BS\eK;\; S\in\pS\}\subseteq\bigvee\{ S\eK;\; S\in\pS\}=\eK^{\vee}.$$
Hence, $\eK^{\vee}\in\Lat(\pL_\pS)$. By the definition \eqref{eq:image-hull}, $\eK^{\vee}$ contains $S\eK$ for every $S\in\pS$, and 
every subspace with this property contains $\eK^{\vee}$. A subspace contains $S\eK$ if and only if it contains $\overline{S\eK}$. 
Hence, $\eK^{\vee}=\bigvee\{\overline{S\eK};\;S\in\pS\}$. Since $S\{0\}=\{0\}$ for every $S\in\pS$, we have $\{0\}^{\vee}=\{0\}$.

If $A\in\pR_\pS$, then $SA\in\pS$ for every $S\in\pS$, and therefore $S(Ax)=(SA)x\in\eL$ for every $x\in\eL^{\wedge}$. Hence,
$Ax\in S^{-1}(\eL)$ for all $x\in\eL^{\wedge}$ and $S\in\pS$, that is, $A\eL^{\wedge}\subseteq\eL^{\wedge}$. Thus,
$\eL^{\wedge}\in\Lat(\pR_\pS)$. It is clear that $S\eL^{\wedge}\subseteq\eL$ for every $S\in\pS$. If $\eW$ is a subspace of $\eX$
such that $S\eW\subseteq\eL$ for every $S\in\pS$, then $\eW\subseteq\bigwedge\{S^{-1}(\eL);\;S\in\pS\}=\eL^{\wedge}$. Thus,
$\eL^{\wedge}$ is the largest subspace that is mapped into $\eL$ by every $S\in\pS$. In particular, $\eY^{\wedge}=\eX$, because
$S\eX\subseteq\eY$ for every $S\in\pS$.

(ii) If $\eK_1\subseteq\eK_2$, then $S\eK_1\subseteq S\eK_2$ for every $S\in\pS$, and therefore
$\eK_1^{\vee}\subseteq\eK_2^{\vee}$. Similarly, if $\eL_1\subseteq\eL_2$, then $S^{-1}(\eL_1)\subseteq S^{-1}(\eL_2)$ for every
$S\in\pS$, and therefore $\eL_1^{\wedge}\subseteq\eL_2^{\wedge}$. 

For every $i\in J$, we have $\bigwedge_j\eK_j\subseteq \eK_i$ and therefore
$\big(\bigwedge_j\eK_j\big)^{\vee}\subseteq \eK_{i}^{\vee}$, which gives 
$\big(\bigwedge_j\eK_j\big)^{\vee}\subseteq \bigwedge_i\eK_{i}^{\vee}$. Similarly, $\eK_i\subseteq\bigvee_j\eK_j$ and therefore 
$\eK_{i}^{\vee}\subseteq\big(\bigvee_j\eK_j\big)^{\vee}$, which gives 
$\bigvee_i \eK_{i}^{\vee}\subseteq\big(\bigvee_j\eK_j\big)^{\vee}$. To prove 
$\bigvee_i \eK_{i}^{\vee}\supseteq\big(\bigvee_j\eK_j\big)^{\vee}$, let $S\in\pS$ be arbitrary. Then $S\eK_j\subseteq\eK_{j}^{\vee}$
for every $j\in J$, by \eqref{eq:image-hull}. Since $S$ is linear, it maps the linear span of $\bigcup_j\eK_j$ into $\bigvee_j\eK_{j}^{\vee}$. 
By continuity, $S\big(\bigvee_j\eK_j\big)\subseteq\bigvee_j\eK_{j}^{\vee}$. Since, by (i), $\big(\bigvee_j \eK_j\big)^{\vee}$ is the 
smallest subspace of $\eY$ which contains $S\big(\bigvee_j\eK_j\big)$ for every $S\in\pS$, we conclude that 
$\big(\bigvee_j \eK_j\big)^{\vee}\subseteq\bigvee_j\eK_{j}^{\vee}$. This proves \eqref{eq:join-meet-image-hull}, and
\eqref{eq:join-meet-preimage-hull} is proved similarly.

(iii) We will show that each of the inclusions in \eqref{eq:image-preimage-inclusions} holds if and only if $S\eK\subseteq\eL$ for
every $S\in\pS$. If $\eK\subseteq\eL^{\wedge}$, then $S\eK\subseteq S\eL^{\wedge}\subseteq\eL$ for every $S\in\pS$. On the other
hand, if $S\eK\subseteq\eL$ for every $S\in\pS$, then $\eK\subseteq\eL^{\wedge}$, because $\eL^{\wedge}$ is the largest subspace
of $\eX$ with this property, by (i). Similarly, if $\eK^{\vee}\subseteq\eL$, then $S\eK\subseteq\eK^{\vee}\subseteq\eL$ for every
$S\in\pS$. On the other hand, if $S\eK\subseteq\eL$ for every $S\in\pS$, then $\eK^{\vee}\subseteq\eL$, because $\eK^{\vee}$ is the
smallest subspace of $\eY$ which contains $S\eK$ for every $S\in\pS$, by (i).

(iv) The first inclusion in \eqref{eq:imagepreimage-preimageimage} follows from (iii) applied to $\eL=\eK^{\vee}$, and the
second one follows from (iii) applied to $\eK=\eL^{\wedge}$. Since, by (ii), $\cdot^{\vee}$ preserves the ordering, the first
inclusion in \eqref{eq:imagepreimage-preimageimage} gives $\eK^{\vee}\subseteq\big(\eK^{\vee\wedge}\big)^{\vee}$. By the second
inclusion in \eqref{eq:imagepreimage-preimageimage}, applied to $\eL=\eK^{\vee}$, we have
$\big(\eK^{\vee}\big)^{\wedge\vee}\subseteq\eK^{\vee}$. Since $\big(\eK^{\vee\wedge}\big)^{\vee}$ and
$\big(\eK^{\vee}\big)^{\wedge\vee}$ denote the same subspace, the first part of \eqref{eq:idempotent} holds. Similarly,
$\big(\eL^{\wedge\vee}\big)^{\wedge}\subseteq\eL^{\wedge}$, by (ii) and the second inclusion in
\eqref{eq:imagepreimage-preimageimage}, and $\eL^{\wedge}\subseteq\big(\eL^{\wedge}\big)^{\vee\wedge}$, by the first inclusion
in \eqref{eq:imagepreimage-preimageimage} applied to $\eK=\eL^{\wedge}$. Since $\big(\eL^{\wedge\vee}\big)^{\wedge}$ and
$\big(\eL^{\wedge}\big)^{\vee\wedge}$ denote the same subspace, the second part of \eqref{eq:idempotent} holds.
\end{proof}

Let
\begin{equation} \label{eq:right-fixed}
\fR_{\pS}=\{ \eM\in\fC(\eX);\; \eM^{\vee\wedge}=\eM\}
\end{equation}
and
\begin{equation} \label{eq:regular-family}
\fL_{\pS}=\{ \eN\in\fC(\eY);\; \eN^{\wedge\vee}=\eN\}.
\end{equation}
These families of fixed points of the mappings $\cdot^{\vee\wedge}$ and $\cdot^{\wedge\vee}$ are contained in $\Lat(\pR_\pS)$ and 
$\Lat(\pL_\pS)$, respectively. Indeed, if $\eM\in\fC(\eX)$ is such that $\eM^{\vee\wedge}=\eM$, then $\eM\in\Lat(\pR_\pS)$, by 
Proposition~\ref{prop:hulls}~(i). Similarly, $\eN^{\wedge\vee}=\eN$ implies $\eN\in\Lat(\pL_\pS)$. By \eqref{eq:idempotent}, 
$\eL^{\wedge}$ is a fixed point of $\cdot^{\vee\wedge}$ for every $\eL\in\fC(\eY)$, and $\eK^{\vee}$ is a fixed point of 
$\cdot^{\wedge\vee}$ for every $\eK\in\fC(\eX)$. On the other hand, every fixed point $\eM$ of $\cdot^{\vee\wedge}$ is of the form 
$\eM=(\eM^{\vee})^{\wedge}$, and every fixed point $\eN$ of $\cdot^{\wedge\vee}$ is of the form $\eN=(\eN^{\wedge})^{\vee}$.
Since $\eK^{\vee\wedge}=(\eK^{\vee})^{\wedge}$ and $\eL^{\wedge\vee}=(\eL^{\wedge})^{\vee}$, this gives
\begin{equation} \label{eq:fixed-points-images}
\begin{split}
\fR_\pS&=\{\eL^{\wedge};\;\eL\in\fC(\eY)\}=\{\eK^{\vee\wedge};\;\eK\in\fC(\eX)\},\\
\fL_\pS&=\{\eK^{\vee};\;\eK\in\fC(\eX)\}=\{\eL^{\wedge\vee};\;\eL\in\fC(\eY)\}.
\end{split}
\end{equation}
In particular, $\eM^{\vee}\in\fL_{\pS}$ for $\eM\in\fR_{\pS}$, and $\eN^{\wedge}\in\fR_{\pS}$ for $\eN\in\fL_{\pS}$.
We denote the restrictions of $\cdot^{\vee}$ and $\cdot^{\wedge}$ to $\fR_{\pS}$ and $\fL_{\pS}$ by $\phi_\pS$ and
$\psi_\pS$, respectively. To be precise,
\begin{equation} \label{eq:regular-map}
\begin{split}
\phi_\pS&\colon\fR_{\pS}\to\fL_{\pS},\qquad\phi_\pS(\eM)=\eM^{\vee}\quad\text{for every}
\;\eM\in \fR_{\pS},\\[1mm]
\psi_\pS&\colon\fL_{\pS}\to\fR_{\pS},\qquad\psi_\pS(\eN)=\eN^{\wedge}\quad\text{for every}
\;\eN\in \fL_{\pS}.
\end{split}
\end{equation}
For subspace maps on Hilbert spaces, related semilattices and co-maps were studied by Erdos \cite[\S\S3--4]{Erd}.

\begin{proposition} \label{prop:regular-map-properties}
The mappings $\phi_\pS$ and $\psi_\pS$ are bijections which are inverses of each other. They preserve the ordering in
both directions.
\end{proposition}

\begin{proof}
If $\eM\in\fR_{\pS}$, then $\psi_\pS\big(\phi_\pS(\eM)\big)=\eM^{\vee\wedge}=\eM$. If $\eN\in\fL_{\pS}$, then
$\phi_\pS\big(\psi_\pS(\eN)\big)=\eN^{\wedge\vee}=\eN$. Hence, $\phi_\pS$ and $\psi_\pS$ are bijections which are inverses
of each other. Both mappings preserve the ordering, by Proposition~\ref{prop:hulls}~(ii). Since they are inverses of each
other, they preserve the ordering in both directions.
\end{proof}

For a non-empty family $\{\eM_j;\;j\in J\}\subseteq\fR_{\pS}$ and a non-empty family $\{\eN_j;\;j\in J\}\subseteq\fL_{\pS}$, let
\begin{equation} \label{eq:new-join}
\bigsqcup_{j\in J}\eM_j=\big(\bigvee_{j\in J}\eM_{j}^{\vee}\big)^{\wedge}
\end{equation}
and
\begin{equation} \label{eq:new-meet}
\bigsqcap_{j\in J}\eN_j=\big(\bigwedge_{j\in J}\eN_{j}^{\wedge}\big)^{\vee}.
\end{equation}
Since $\eM_j=\eM_{j}^{\vee\wedge}$ and $\eN_j=\eN_{j}^{\wedge\vee}$ for all $j\in J$, it follows from
\eqref{eq:join-meet-preimage-hull} and \eqref{eq:join-meet-image-hull} that
\begin{equation} \label{eq:join-newjoin-inclusion}
\bigvee_{j\in J}\eM_{j}\subseteq\bigsqcup_{j\in J}\eM_j\qquad\text{and}\qquad
\bigsqcap_{j\in J}\eN_{j}\subseteq\bigwedge_{j\in J}\eN_j.
\end{equation}
These inclusions can be proper, that is, $\fR_\pS$ need not be closed under joins and $\fL_\pS$ need not be closed under
meets (see Example~\ref{ex:pendulum-up-down}). For infinite families this can happen even if $\fR_\pS$ is totally ordered
by inclusion (see Example~\ref{ex:chain-not-join-closed}).

Nevertheless, $\fR_\pS$ and $\fL_\pS$ are complete lattices with respect to inclusion. Only one of their lattice
operations is inherited from $\fC(\eX)$ and $\fC(\eY)$, respectively. Let $\fF$ be a family of subspaces of $\eX$ or of
$\eY$. If $\fF$ is closed under the meets of all non-empty subfamilies, and each non-empty subfamily
$\{\eM_j;\;j\in J\}\subseteq\fF$ has a least upper bound $\bigsqcup_{j\in J}\eM_j$ in $\fF$, then we say that $\fF$ is a
{\em complete $\sqcup\wedge$-lattice}. Similarly, if $\fF$ is closed under the joins of all non-empty subfamilies, and each
non-empty subfamily $\{\eN_j;\;j\in J\}\subseteq\fF$ has a greatest lower bound $\bigsqcap_{j\in J}\eN_j$ in $\fF$, then
$\fF$ is a {\em complete $\vee\sqcap$-lattice}.

\begin{proposition}\label{prop:mixed-lattices}
{\rm (i)} The family $\fL_{\pS}$ is a complete $\vee\sqcap$-lattice. The greatest lower bound of a non-empty family
$\{\eN_j;\;j\in J\}\subseteq\fL_\pS$ is given by \eqref{eq:new-meet}. The least element of $\fL_{\pS}$ is $\{0\}$ and the
largest one is $\eX^{\vee}$.

{\rm (ii)} The family $\fR_{\pS}$ is a complete $\sqcup\wedge$-lattice. The least upper bound of a non-empty family
$\{\eM_j;\;j\in J\}\subseteq\fR_\pS$ is given by \eqref{eq:new-join}. The least element of $\fR_{\pS}$ is
$\{0\}^{\wedge}=\bigwedge\{\Ker(S);\; S\in\pS\}$ and the largest one is $\eX$.

{\rm (iii)} For every non-empty family $\{\eM_j;\; j\in J\}\subseteq\fR_{\pS}$,
\begin{equation} \label{eq:regular-map-meet-join-preserving}
\phi_\pS\big(\bigwedge_{j\in J}\eM_j\big)=\bigsqcap_{j\in J}\phi_\pS(\eM_j)\qquad\text{and}\qquad
\phi_\pS\big(\bigsqcup_{j\in J}\eM_j \big)=\bigvee_{j\in J}\phi_\pS(\eM_j).
\end{equation}
\end{proposition}

\begin{proof}
(i) Let $\{\eN_j;\; j\in J\}\subseteq \fL_{\pS}$ be a non-empty family. By \eqref{eq:join-meet-image-hull},
$\bigvee_{j}\eN_j=\bigvee_{j}\eN_{j}^{\wedge\vee}=\big(\bigvee_{j}\eN_{j}^{\wedge}\big)^{\vee}\in\fL_{\pS}$. Hence, $\fL_{\pS}$ is
closed under joins. If $\eL\in\fC(\eY)$, then $\eL^{\wedge\vee}$ is the largest subspace in $\fL_\pS$ which is contained in $\eL$. 
Indeed, we have $\eL^{\wedge\vee}\subseteq\eL$, by \eqref{eq:imagepreimage-preimageimage}, and $\eL^{\wedge\vee}\in\fL_\pS$, 
by \eqref{eq:fixed-points-images}. If $\eN\in\fL_\pS$ is contained in $\eL$, then $\eN=\eN^{\wedge\vee}\subseteq\eL^{\wedge\vee}$.
Applying this to $\eL=\bigwedge_{j}\eN_j$, we see that the greatest lower bound of $\{\eN_j;\; j\in J\}$ in $\fL_\pS$ is
$\big(\bigwedge_{j}\eN_j\big)^{\wedge\vee}=\big(\bigwedge_{j}\eN_j^{\wedge}\big)^{\vee}=\bigsqcap_{j\in J}\eN_j$, where the first 
equality holds by \eqref{eq:join-meet-preimage-hull}. The least element of $\fL_\pS$ is $\{0\}=\{0\}^{\vee}$.
Since $\fL_\pS=\{\eK^{\vee};\;\eK\in\fC(\eX)\}$, \eqref{eq:fixed-points-images}, and $\eK^{\vee}\subseteq\eX^{\vee}$ for every 
$\eK\in\fC(\eX)$, the largest element of $\fL_\pS$ is $\eX^{\vee}$.

(ii) Let $\{\eM_j;\; j\in J\}\subseteq \fR_{\pS}$ be a non-empty family. By \eqref{eq:join-meet-preimage-hull},
$\bigwedge_{j}\eM_j=\bigwedge_{j}\eM_{j}^{\vee\wedge}=\big(\bigwedge_{j}\eM_{j}^{\vee}\big)^{\wedge}\in\fR_\pS$. Hence, 
$\fR_\pS$ is closed under meets. If $\eK\in\fC(\eX)$, then $\eK^{\vee\wedge}$ is the smallest subspace in $\fR_\pS$ which contains 
$\eK$. Indeed, $\eK\subseteq\eK^{\vee\wedge}$, by \eqref{eq:imagepreimage-preimageimage}, and $\eK^{\vee\wedge}\in\fR_\pS$, by
\eqref{eq:fixed-points-images}. If $\eM\in\fR_\pS$ contains $\eK$, then $\eK^{\vee\wedge}\subseteq\eM^{\vee\wedge}=\eM$,
by Proposition~\ref{prop:hulls}~(ii). Applying this to $\eK=\bigvee_{j}\eM_j$, we see that the least upper bound of
$\{\eM_j;\; j\in J\}$ in $\fR_\pS$ is
$\big(\bigvee_{j}\eM_j\big)^{\vee\wedge}=\big(\bigvee_{j}\eM_j^{\vee}\big)^{\wedge}=\bigsqcup_{j}\eM_j$, where the first equality 
holds by \eqref{eq:join-meet-image-hull}. The least element of $\fR_\pS$ is 
$\{0\}^{\vee\wedge}=\{0\}^{\wedge}=\bigwedge\{\Ker(S);\; S\in\pS\}$, and the largest one is $\eY^{\wedge}=\eX$.

(iii) By Proposition~\ref{prop:regular-map-properties}, $\phi_\pS$ is a bijection which preserves the ordering in both
directions. Hence, it maps the greatest lower bound of a family in $\fR_\pS$ to the greatest lower bound of its image in
$\fL_\pS$, and the least upper bound to the least upper bound. By (i) and (ii), this is \eqref{eq:regular-map-meet-join-preserving}.
\end{proof}

We are now ready to prove the main result of this section.

\begin{theorem} \label{thm:unique-regular-ss}
For a reflexive space $\pS\subseteq\pB(\eX,\eY)$, the subspace system $(\fR_\pS,\phi_\pS)$ is the unique
regular subspace system such that $\pS=\Mod(\fR_\pS,\phi_\pS)$.
\end{theorem}

\begin{proof}
We first show that $\pS=\Mod(\fR_\pS,\phi_\pS)$. If $S\in\pS$ and $\eM\in\fR_\pS$, then $S\eM\subseteq\eM^{\vee}=\phi_\pS(\eM)$.
Hence, $\pS\subseteq\Mod(\fR_\pS,\phi_\pS)$. To prove the opposite inclusion, note that, by
Theorem~\ref{thm:reflexive-space}, there exists a subspace system $(\fM,\phi)$ such that $\pS=\Mod(\fM,\phi)$. Let
$\eM\in\fM$. Then $S\eM\subseteq\phi(\eM)$ for every $S\in\pS$, and therefore $\eM^{\vee}\subseteq\phi(\eM)$, by
Proposition~\ref{prop:hulls}~(i). Moreover, $\eM\subseteq\eM^{\vee\wedge}$, by \eqref{eq:imagepreimage-preimageimage}, and
$\eM^{\vee\wedge}\in\fR_\pS$, by \eqref{eq:fixed-points-images}. If $T\in\Mod(\fR_\pS,\phi_\pS)$, then
$$T\eM\subseteq T\eM^{\vee\wedge}\subseteq\phi_\pS(\eM^{\vee\wedge})=
\big(\eM^{\vee\wedge}\big)^{\vee}=\eM^{\vee}\subseteq\phi(\eM),$$
where we used \eqref{eq:idempotent}. Since $\eM\in\fM$ is arbitrary, $T\in\Mod(\fM,\phi)=\pS$. Thus, 
$\Mod(\fR_\pS,\phi_\pS)\subseteq\pS$.

Since $\pS=\Mod(\fR_\pS,\phi_\pS)$, the hulls under $\Mod(\fR_\pS,\phi_\pS)$ are the hulls under $\pS$. By
\eqref{eq:right-fixed} and \eqref{eq:regular-map}, $\fR_\pS=\{\eK\in\fC(\eX);\;\eK=\eK^{\vee\wedge}\}$ and
$\phi_\pS(\eM)=\eM^{\vee}$ for every $\eM\in\fR_\pS$. By \eqref{eq:regular-short}, $(\fR_\pS,\phi_\pS)$ is regular.

It remains to prove the uniqueness. Let $(\fM',\phi')$ be a regular subspace system such that $\Mod(\fM',\phi')=\pS$. Then
the hulls under $\Mod(\fM',\phi')$ are the hulls under $\pS$. By \eqref{eq:regular-short},
$\fM'=\{\eK\in\fC(\eX);\;\eK=\eK^{\vee\wedge}\}=\fR_\pS$ and $\phi'(\eM)=\eM^{\vee}=\phi_\pS(\eM)$ for every $\eM\in\fM'$.
Hence, $(\fM',\phi')=(\fR_\pS,\phi_\pS)$.
\end{proof}

Since $(\fR_\pS,\phi_\pS)$ is the unique regular subspace system such that $\pS=\Mod(\fR_\pS,\phi_\pS)$, we call it 
{\em the regular subspace system of $\pS$}. Note that the uniqueness in Theorem~\ref{thm:unique-regular-ss} follows directly from 
(R1) and (R2), because both conditions refer to $\Mod(\fM,\phi)$.

\begin{example} \label{ex:chain-not-join-closed}
In this example, we show that $\fR_\pS$ need not be closed under the joins of $\fC(\eX)$, even if it is totally ordered by inclusion. 
Let $\eX=\eU\oplus\eV$, where $\eU, \eV$ are subspaces of $\eX$ such that $\Dim\eU=\infty$ and $\eV\ne\{0\}$. Denote by $P$ 
the projection onto $\eU$ along $\eV$. Assume that there exists a complete nest $\fN\subseteq\fC(\eU)$, that is, a totally ordered 
subspace lattice of $\eU$, such that $\eU=\bigvee\{\eK\in\fN;\; \eK\subsetneq \eU\}$. For instance, if $\eU$ has a Schauder basis 
$(e_j)_ {j\in\bN}$, then the nest $\{\{0\},\eU\}\cup\{\Span\{e_1,\dots,e_n\};\;n\in\bN\}$ has this property. Note that $\{0\},\eU\in\fN$. Let 
$\fM=\fN\cup\{\eX\}$ and define $\phi\colon\fM\to\fC(\eX)$ by $\phi(\eN)=\eN$ if $\eN\in\fN$ and $\phi(\eX)=\eU$. Denote 
$\pS=\Mod(\fM,\phi)$. Hence, an operator $S\in\pB(\eX)$ belongs to $\pS$ if and only if $S\eN\subseteq\eN$ for every $\eN\in\fN$ 
and $\ran(S)\subseteq\eU$. Note that $P\in\pS$, and that all rank-one operators $u\otimes\xi$, where $u\in\eU$ and 
$\xi\in\eU^{\perp}$ are non-zero, belong to $\pS$.

We claim that $\eL^{\wedge}\in\fN$ if $\eL\in\fC(\eX)$ is such that $\eU\not\subseteq\eL$. To prove this, let $x\in\eL^{\wedge}$. If
$x\notin\eU$, then there exists $\xi\in\eU^{\perp}$ such that $\langle x,\xi\rangle=1$, and $u=(u\otimes\xi)x\in\eL$ for every
$u\in\eU$. This is impossible since $\eU\not\subseteq\eL$. Hence, $x\in\eU$ and consequently $\eL^{\wedge}\subseteq\eU$. Let 
$A\in\Alg(\fN)\subseteq\pB(\eU)$ and let $\widehat{A}=AP\in\pB(\eX)$. If $S\in\pS$, then 
$S\widehat{A}\eN=SA\eN\subseteq S\eN\subseteq\eN$ for every $\eN\in\fN$, and 
$\ran(S\widehat{A})\subseteq\ran(S)\subseteq\eU$. Hence, $S\widehat{A}\in\pS$. 
Let $x\in\eL^{\wedge}$ and $S\in\pS$ be arbitrary. Since $x\in\eU$ and $S\widehat{A}\in\pS$, we have $S(Ax)=S\widehat{A}x\in\eL$, 
by the definition of $\eL^{\wedge}$. Since $S\in\pS$ is arbitrary, it follows that $Ax\in\eL^{\wedge}$. Thus, 
$A\eL^{\wedge}\subseteq\eL^{\wedge}$, that is, $\eL^{\wedge}\in\Lat\Alg(\fN)$. Hence, $\eL^{\wedge}\in\fN$, since
complete nests are reflexive (see \cite[Theorem 2]{Bra}; for Hilbert spaces, see also \cite[Theorem 3.4]{Rin1}). This proves the claim.
If $\eU\subseteq\eL$, then $S\eX\subseteq\eU\subseteq\eL$ for every $S\in\pS$, and therefore $\eL^{\wedge}=\eX$.

Let $\eN\in\fN$. Since $S\eN\subseteq\eN$ for every $S\in\pS$, and $P\eN=\eN$, where $P\in\pS$, we have $\eN^{\vee}=\eN$.
Similarly, $\eX^{\vee}=\eU$, because $\ran(S)\subseteq\eU$ for every $S\in\pS$ and $P\eX=\eU$. Assume that $\eN\ne\eU$.
Then $\eU\not\subseteq\eN$, and therefore $\eN^{\wedge}\subseteq\eU$, by the previous paragraph. If $x\in\eN^{\wedge}$, then
$x=Px\in\eN$. On the other hand, $\eN\subseteq\eN^{\wedge}$, because $S\eN\subseteq\eN$ for every $S\in\pS$. Hence,
$\eN^{\vee\wedge}=\eN^{\wedge}=\eN$, that is, $\eN\in\fR_\pS$. However, $\eU^{\vee\wedge}=\eU^{\wedge}=\eX\ne\eU$, by the
previous paragraph. Hence, $\eU\notin\fR_\pS$. By \eqref{eq:fixed-points-images} and the previous paragraph, every subspace in
$\fR_\pS$ either belongs to $\fN$ or is equal to $\eX$. It follows that $\fR_\pS=(\fN\setminus\{\eU\})\cup\{\eX\}$ and $\phi_\pS$
is given by $\phi_\pS(\eN)=\eN$ if $\eN\in\fN\setminus\{\eU\}$ and $\phi_\pS(\eX)=\eU$. By 
Theorem~\ref{thm:unique-regular-ss}, $(\fM,\phi)$ is not regular, because $\eU\not\in\fR_\pS$.

The family $\fR_\pS$ is totally ordered by inclusion, but it is not closed under joins. Indeed, 
$\bigvee\{\eK\in\fN;\;\eK\subsetneq \eU\}=\eU$, by assumption, and $\eU\notin\fR_\pS$. The join in $\fR_\pS$ is
$$\bigsqcup\{\eK\in\fN;\; \eK\subsetneq \eU\}=\Big(\bigvee\{\eK^{\vee};\;\eK\in\fN,\;\eK\subsetneq\eU\}\Big)^{\wedge}=
\eU^{\wedge}=\eX.$$
Note that the assumption $\Dim\eU=\infty$ is needed, because a complete nest in a finite-dimensional space is finite, and then $\eU$
has an immediate predecessor in $\fN$. \qed
\end{example}

\begin{proposition} \label{prop:right-left-algebras-alg}
If $\pS\subseteq\pB(\eX,\eY)$ is a reflexive space, then $\pR_\pS=\Alg(\fR_\pS)$ and $\pL_\pS=\Alg(\fL_\pS)$.
\end{proposition}

\begin{proof}
Since $\fR_\pS\subseteq\Lat(\pR_\pS)$ and $\fL_\pS\subseteq\Lat(\pL_\pS)$, as noted after \eqref{eq:regular-family},
we have $\pR_\pS\subseteq\Alg(\fR_\pS)$ and $\pL_\pS\subseteq\Alg(\fL_\pS)$.

If $A\in\Alg(\fR_\pS)$ and $S\in\pS$, then $SA\eM\subseteq S\eM\subseteq\phi_\pS(\eM)$ for every $\eM\in\fR_\pS$, which
means that $SA\in\Mod(\fR_\pS,\phi_\pS)$. By Theorem~\ref{thm:unique-regular-ss}, $SA\in\pS$. Since $S\in\pS$ is arbitrary, it follows 
that $A\in\pR_\pS$. Thus, $\Alg(\fR_\pS)\subseteq\pR_\pS$.

Let now $B\in\Alg(\fL_\pS)$ and $S\in\pS$ be arbitrary. If $\eM\in\fR_\pS$, then $\phi_\pS(\eM)\in\fL_\pS$, and therefore
$BS\eM\subseteq B\phi_\pS(\eM)\subseteq\phi_\pS(\eM)$. Hence, $BS\in\Mod(\fR_\pS,\phi_\pS)$ and therefore $BS\in\pS$,
by Theorem~\ref{thm:unique-regular-ss}. Since $S\in\pS$ is arbitrary, it follows that $B\in\pL_\pS$. Thus, 
$\Alg(\fL_\pS)\subseteq\pL_\pS$.
\end{proof}

Since $\pA\subseteq\Alg(\fF)$ if and only if $\fF\subseteq\Lat(\pA)$, for every set $\pA$ of operators and every family $\fF$ of
subspaces, Proposition~\ref{prop:right-left-algebras-alg} can be restated as follows. If $\pA\subseteq\pB(\eX)$ and 
$\pC\subseteq\pB(\eY)$ are algebras, then
\begin{equation} \label{eq:modules}
\pS\pA\subseteq\pS\iff\fR_\pS\subseteq\Lat(\pA)\qquad\text{and}\qquad\pC\pS\subseteq\pS\iff\fL_\pS\subseteq\Lat(\pC).
\end{equation}

Now we will show that similar reflexive spaces have equivalent regular subspace systems.

\begin{proposition} \label{prop:similar-reflexive-spaces-equivalent-subspace-systems}
Reflexive spaces $\pS,\pT\subseteq\pB(\eX,\eY)$ are similar if and only if the regular subspace systems of $\pS$
and $\pT$ are equivalent. Moreover, if $B\pS=\pT A$, where $A\in\pB(\eX)$ and $B\in\pB(\eY)$ are invertible, then
$\fR_\pT=\theta_A(\fR_\pS)$ and $\phi_\pT\theta_A=\theta_B\phi_\pS$.
\end{proposition}

\begin{proof}
Assume that $B\pS=\pT A$, where $A\in\pB(\eX)$ and $B\in\pB(\eY)$ are invertible. Then $\pT=\{BSA^{-1};\; S\in\pS\}$. Denote by
$\eK^{\vee_\pS}$, $\eL^{\wedge_\pS}$ the hulls under $\pS$, and by $\eK^{\vee_\pT}$, $\eL^{\wedge_\pT}$ the hulls under $\pT$. We
claim that
\begin{equation} \label{eq:similar-hulls}
(A\eK)^{\vee_\pT}=B\eK^{\vee_\pS}\quad(\eK\in\fC(\eX))\qquad\text{and}\qquad
(B\eL)^{\wedge_\pT}=A\eL^{\wedge_\pS}\quad(\eL\in\fC(\eY)).
\end{equation}
Since $B$ is invertible, $B\overline{S\eK}=\overline{BS\eK}$ for every $S\in\pS$. Clearly, $\theta_B$ preserves arbitrary joins
as it is a lattice automorphism of $\fC(\eY)$. Hence, by Proposition~\ref{prop:hulls}~(i),
$$(A\eK)^{\vee_\pT}=\bigvee\{\overline{BSA^{-1}A\eK};\;S\in\pS\}=\bigvee\{B\overline{S\eK};\;S\in\pS\}
=B\big(\bigvee\{\overline{S\eK};\;S\in\pS\}\big)=B\eK^{\vee_\pS}.$$
Let $S\in\pS$ and $T=BSA^{-1}$. For $x\in\eX$, we have
\begin{align*}
x\in T^{-1}(B\eL)&\iff BSA^{-1}x\in B\eL\iff SA^{-1}x\in\eL\\
&\iff A^{-1}x\in S^{-1}(\eL)\iff x\in A\big(S^{-1}(\eL)\big).
\end{align*}
The second equivalence holds because $B$ is injective, and the last one because $A$ is bijective. Hence,
$T^{-1}(B\eL)=A\big(S^{-1}(\eL)\big)$. Since $\theta_A$ is a lattice automorphism of $\fC(\eX)$, it preserves arbitrary meets. It follows 
that
$$(B\eL)^{\wedge_\pT}=\bigwedge\{A\big(S^{-1}(\eL)\big);\;S\in\pS\}=
A\big(\bigwedge\{S^{-1}(\eL);\;S\in\pS\}\big)=A\eL^{\wedge_\pS}.$$
This proves \eqref{eq:similar-hulls}.

Let $\eK\in\fC(\eX)$. By \eqref{eq:similar-hulls}, applied first to $\eK$ and then to $\eL=\eK^{\vee_\pS}$,
$$(A\eK)^{\vee_\pT\wedge_\pT}=\big(B\eK^{\vee_\pS}\big)^{\wedge_\pT}=A\eK^{\vee_\pS\wedge_\pS}.$$
Since $A$ is injective, $A\eK=(A\eK)^{\vee_\pT\wedge_\pT}$ if and only if $\eK=\eK^{\vee_\pS\wedge_\pS}$. By
\eqref{eq:right-fixed}, this means that $A\eK\in\fR_\pT$ if and only if $\eK\in\fR_\pS$. Since $\theta_A$ is a bijection of
$\fC(\eX)$, it follows that $\fR_\pT=\theta_A(\fR_\pS)$. Moreover, if $\eK\in\fR_\pS$, then, by \eqref{eq:similar-hulls},
$$\phi_\pT\theta_A(\eK)=(A\eK)^{\vee_\pT}=B\eK^{\vee_\pS}=\theta_B\phi_\pS(\eK).$$
Thus, \eqref{eq24} holds for $(\fR_\pS,\phi_\pS)$ and $(\fR_\pT,\phi_\pT)$, that is, the equivalence
$(\fR_\pS,\phi_\pS)\cong(\fR_\pT,\phi_\pT)$ is implemented by $(A,B)$.

To prove the opposite implication, assume that the equivalence $(\fR_\pS,\phi_\pS)\cong (\fR_\pT,\phi_\pT)$ is implemented
by invertible operators $A\in\pB(\eX)$ and $B\in\pB(\eY)$. By Theorem~\ref{thm:unique-regular-ss} and
Proposition~\ref{prop:equivalent-ss-similar-spaces},
$\pT=\Mod(\fR_\pT,\phi_\pT)=B\Mod(\fR_\pS,\phi_\pS)A^{-1}=B\pS A^{-1}$. Hence, $\pS$ and $\pT$ are similar.
\end{proof}

\begin{corollary} \label{cor:equivalent-regular}
Let $(\fM,\phi)$ and $(\fN,\psi)$ be equivalent subspace systems. Then $(\fM,\phi)$ is regular if and only if $(\fN,\psi)$ is regular. In 
particular, if $\fL\subseteq\fC(\eX)$ is a reflexive subspace lattice and $C\in\pB(\eX)$ is invertible, then the subspace system 
$(\fL,\phi_C)$, where $\phi_C(\eM)=C\eM$ $(\eM\in\fL)$, is regular.
\end{corollary}

\begin{proof}
Assume that the equivalence of $(\fM,\phi)$ and $(\fN,\psi)$ is implemented by $(A,B)$, and that $(\fM,\phi)$ is regular. Put 
$\pS=\Mod(\fM,\phi)$ and $\pT=\Mod(\fN,\psi)$. By Theorem~\ref{thm:unique-regular-ss}, $(\fM,\phi)=(\fR_\pS,\phi_\pS)$, and by
Proposition~\ref{prop:equivalent-ss-similar-spaces}, $B\pS=\pT A$. Now 
Proposition~\ref{prop:similar-reflexive-spaces-equivalent-subspace-systems} gives $\fR_\pT=\theta_A(\fM)=\fN$ and
$\phi_\pT=\theta_B\phi\,\theta_A^{-1}=\psi$, where the last equality holds by \eqref{eq24}. Hence, $(\fN,\psi)=(\fR_\pT,\phi_\pT)$
is regular, by Theorem~\ref{thm:unique-regular-ss}. The opposite implication follows by symmetry, because ``$\,\cong$'' is
an equivalence relation.

For the second assertion, note that $(\fL,\iota)\cong(\fL,\phi_C)$ and that the equivalence is implemented by $(I,C)$.
By Proposition~\ref{prop:subspace-lattice-regular}, $(\fL,\iota)$ is regular, which implies, by the first part of this proof, that 
$(\fL,\phi_C)$ is regular, too.
\end{proof}

\section{Reflexive spaces which are algebras} \label{sec:algebras}

In this section, we assume that $\eX=\eY$ and consider the question of when a reflexive space $\pS\subseteq\pB(\eX)$ is an algebra.
We answer the question in terms of the regular subspace system $(\fR_\pS,\phi_\pS)$ and the family 
$\fL_\pS=\phi_\pS(\fR_\pS)$. An example illustrates the result. We also describe the reflexive one-sided ideals of an algebra by their 
regular subspace systems. For a reflexive algebra, this gives normal forms of such ideals, and for a self-adjoint algebra of Hilbert space 
operators, it gives an explicit description.

\begin{theorem} \label{thm:reflexive-space-algebra}
The following assertions are equivalent for a reflexive space $\pS\subseteq\pB(\eX)$:

{\rm (a)}  $\pS$ is an algebra;

{\rm (b)} $\phi_\pS(\eM)\subseteq\eM$ for every $\eM\in \fR_\pS$;

{\rm (c)} $\pS$ is a right ideal in $\Alg\bigl(\fR_\pS\bigr)$;

{\rm (d)} $\phi_\pS(\eM)\in\Lat(\pS)$ for every $\eM\in\fR_\pS$;

{\rm (e)} $\pS$ is a left ideal in $\Alg\bigl(\fL_\pS\bigr)$;

{\rm (f)} $\pS$ is an ideal in the algebra $\Alg(\fR_\pS)\cap\Alg(\fL_\pS)$.
\end{theorem}

\begin{proof}
Since $\pS$ is reflexive, $\pR_\pS=\Alg(\fR_\pS)$ and $\pL_\pS=\Alg(\fL_\pS)$, by Proposition~\ref{prop:right-left-algebras-alg}.

(a)$\Rightarrow$(b). If $\pS$ is an algebra, then $\pS\subseteq\pR_\pS$, by \eqref{eq:right-algebra}, and therefore
$\pS\subseteq\Alg(\fR_\pS)$. Hence, $S\eM\subseteq\eM$ for every $S\in\pS$ and every $\eM\in\fR_\pS$. By
Proposition~\ref{prop:hulls}~(i), $\phi_\pS(\eM)=\eM^{\vee}$ is the smallest subspace which contains $S\eM$ for every $S\in\pS$.
Thus, $\phi_\pS(\eM)\subseteq\eM$ for every $\eM\in\fR_\pS$.

(b)$\Rightarrow$(c). If $S\in\pS$ and $\eM\in\fR_\pS$, then $S\eM\subseteq\phi_\pS(\eM)\subseteq\eM$. Hence, 
$\pS\subseteq\Alg(\fR_\pS)$. Since $\Alg(\fR_\pS)=\pR_\pS$, we have $SA\in\pS$ for every $S\in\pS$ and every $A\in\Alg(\fR_\pS)$.
Thus, $\pS$ is a right ideal in $\Alg(\fR_\pS)$.

(c)$\Rightarrow$(d). If $\pS$ is a right ideal, then it is an algebra, that is, $ST\in\pS$ for all $S,T\in\pS$. Let $\eM\in\fR_\pS$ and 
$S\in\pS$ be arbitrary. Then $ST\eM\subseteq\phi_\pS(\eM)$ for every $T\in\pS$ since $ST\in\pS$ for every $T\in\pS$. 
By the linearity and continuity of $S$, we conclude that
$$S\phi_\pS(\eM)=S\big(\bigvee\{T\eM;\;T\in\pS\}\big)\subseteq\bigvee\{ST\eM;\;T\in\pS\}\subseteq\phi_\pS(\eM),$$
that is, $\phi_\pS(\eM)\in\Lat(\pS)$.

(d)$\Rightarrow$(e). Since $\fL_\pS=\phi_\pS(\fR_\pS)$, every subspace in $\fL_\pS$ is invariant for every $S\in\pS$. Hence,
$\pS\subseteq\Alg(\fL_\pS)$ and therefore $\pS\subseteq\pL_\pS$. By \eqref{eq:left-algebra}, $BS\in\pS$ for every $B\in\Alg(\fL_\pS)$ 
and every $S\in\pS$. Thus, $\pS$ is a left ideal in $\Alg(\fL_\pS)$.

(e)$\Rightarrow$(f). Since $\pS$ is a left ideal in $\Alg(\fL_\pS)$, we have $\pS\subseteq\Alg(\fL_\pS)=\pL_\pS$, and therefore 
$ST\in\pS$ for all $S,T\in\pS$. It follows, by \eqref{eq:right-algebra}, that $\pS\subseteq\pR_\pS$, which gives 
$ \pS\subseteq\Alg(\fR_\pS)$ and consequently $\pS\subseteq\Alg(\fR_\pS)\cap\Alg(\fL_\pS)$. Since
$\Alg(\fR_\pS)=\pR_\pS$ and $\Alg(\fL_\pS)=\pL_\pS$, we have $SA\in\pS$ and $AS\in\pS$ for every $S\in\pS$ and every
$A\in\Alg(\fR_\pS)\cap\Alg(\fL_\pS)$, by \eqref{eq:right-algebra} and \eqref{eq:left-algebra}.

(f)$\Rightarrow$(a). Obvious.
\end{proof}

\begin{example}[Continuation of Example~\ref{ex:chain-not-join-closed}] \label{ex:chain-algebra}
Recall that $\eX=\eU\oplus\eV$, where $\eU, \eV$ are subspaces of $\eX$ such that $\Dim\eU=\infty$ and $\eV\ne\{0\}$. We assume 
that $\fN\subseteq\fC(\eU)$ is a complete nest such that $\eU=\bigvee\{\eK\in\fN;\; \eK\subsetneq \eU\}$. Recall also that
$\fM=\fN\cup\{\eX\}$, $\phi(\eN)=\eN$ $(\eN\in\fN)$ and $\phi(\eX)=\eU$.

By Theorem~\ref{thm:reflexive-space-algebra}, $\pS=\Mod(\fM,\phi)$ is an algebra, because $\phi_\pS(\eM)\subseteq\eM$ for every
$\eM\in\fR_\pS$. Moreover, $\Alg(\fR_\pS)$ consists of all operators $A\in\pB(\eX)$ such that $A\eN\subseteq\eN$ for
every $\eN\in\fN\setminus\{\eU\}$. Every such $A$ satisfies $A\eU\subseteq\eU$, because $A$ is continuous and
$\eU=\bigvee\{\eK\in\fN;\;\eK\subsetneq\eU\}$. Since $\fL_\pS=\phi_\pS(\fR_\pS)=\fN$, by 
Example~\ref{ex:chain-not-join-closed}, it follows that $\Alg(\fR_\pS)=\Alg(\fL_\pS)$ and 
$\pS=\{A\in\Alg(\fR_\pS);\;\ran(A)\subseteq\eU\}$.  In accordance with Theorem~\ref{thm:reflexive-space-algebra}~(f), $\pS$ is an
ideal in $\Alg(\fR_\pS)$. Indeed, if $S\in\pS$ and $A\in\Alg(\fR_\pS)$, then $SA,AS\in\Alg(\fR_\pS)$,
$\ran(SA)\subseteq\ran(S)\subseteq\eU$ and $\ran(AS)\subseteq A\eU\subseteq\eU$. Note that $I\notin\pS$, because $\eV\ne\{0\}$. 
Therefore, $\pS\ne\Alg(\fR_\pS)$. \qed
\end{example}

Let $\pE$ be a totally ordered family of partial isometries on a Hilbert space. Denote by $\fM$ the family of all initial spaces
of $E\in\pE$ and let $\phi$ map the initial space of $E$ to its final space. Then the space $\pA_{\mathcal E}$, which is studied in
\cite{CFO} is $\Mod(\fM,\phi)$. The equivalence (a)$\Leftrightarrow$(e) of Theorem~\ref{thm:reflexive-space-algebra} is an
extension of \cite[Theorem 2.2]{CFO}.

The reflexive one-sided ideals of an algebra can be described by their regular subspace systems. Let
$\pA\subseteq\pB(\eX)$ be an algebra and let $\pJ\subseteq\pA$ be a reflexive space. By \eqref{eq:modules}, $\pJ$ is a right
ideal in $\pA$ if and only if $\fR_\pJ\subseteq\Lat(\pA)$, and $\pJ$ is a left ideal in $\pA$ if and only if
$\fL_\pJ\subseteq\Lat(\pA)$. Since $\Lat(\pA)=\Lat\Alg\Lat(\pA)$, the reflexive right (left) ideals of $\pA$ are precisely the
reflexive right (left) ideals of the reflexive algebra $\Alg\Lat(\pA)$ which are contained in $\pA$. 

Let $\fN\subseteq\fC(\eX)$ be a reflexive subspace lattice and let $\pJ\subseteq\pB(\eX)$ be a reflexive space. In what follows,
the hulls are taken under $\pJ$. Define mappings $\widetilde{\phi}_\pJ$ and $\widetilde{\psi}_\pJ$ from $\fN$ to $\fC(\eX)$ by
$$\widetilde{\phi}_\pJ(\eN)=\eN^{\vee}\qquad \text{and}\qquad \widetilde{\psi}_\pJ(\eN)=\eN^{\wedge}\qquad (\eN\in\fN).$$
If $\fR_\pJ\subseteq\fN$, then $\widetilde{\phi}_\pJ$ is an extension of $\phi_\pJ$, and if $\fL_\pJ\subseteq\fN$, then
$\widetilde{\psi}_\pJ$ is an extension of $\psi_\pJ$. Since $\Lat\Alg(\fN)=\fN$, \eqref{eq:modules} shows that $\pJ$ is a right
(left) $\Alg(\fN)$-module if and only if $\fR_\pJ\subseteq\fN$ ($\fL_\pJ\subseteq\fN$). If $\pJ$ is a two-sided ideal in
$\Alg(\fN)$, then it is an algebra, and therefore $\phi_\pJ(\eM)\subseteq\eM$ for every $\eM\in\fR_\pJ$, by
Theorem~\ref{thm:reflexive-space-algebra}.

\begin{proposition} \label{prop:one-sided-ideals}
Assume that $\pJ\subseteq\Alg(\fN)$ is a reflexive space.

{\rm (i)} $\pJ$ is a right ideal in $\Alg(\fN)$ if and only if there exists a mapping $\rho\colon\fN\to\fC(\eX)$ such that
$\rho(\eN)\subseteq\eN$ for every $\eN\in\fN$ and $\pJ=\Mod(\fN,\rho)$. One can take $\rho=\widetilde{\phi}_\pJ$, and
$\widetilde{\phi}_\pJ(\eN)\subseteq\rho(\eN)$ for every $\rho$ determining $\pJ$ and every $\eN\in\fN$.

{\rm (ii)} $\pJ$ is a left ideal in $\Alg(\fN)$ if and only if there exists a mapping $\chi\colon\fN\to\fC(\eX)$ such that
$\eN\subseteq\chi(\eN)$ for every $\eN\in\fN$ and $\pJ=\{T\in\pB(\eX);\;T\chi(\eN)\subseteq\eN\;\text{for all}\;\eN\in\fN\}$. One can
take $\chi=\widetilde{\psi}_\pJ$, and $\chi(\eN)\subseteq\widetilde{\psi}_\pJ(\eN)$ for every $\chi$ determining $\pJ$ and every
$\eN\in\fN$.

{\rm (iii)} $\pJ$ is a two-sided ideal in $\Alg(\fN)$ if and only if there exists a mapping $\tau\colon\fN\to\fN$ such that
$\tau(\eN)\subseteq\eN$ for every $\eN\in\fN$ and $\pJ=\Mod(\fN,\tau)$. One can take $\tau=\widetilde{\phi}_\pJ$.
\end{proposition}

\begin{proof}
As noted before the proposition, $\pJ$ is a right ideal if and only if
$\fR_\pJ\subseteq\fN$, and a left ideal if and only if $\fL_\pJ\subseteq\fN$. Since $\pJ\subseteq\Alg(\fN)$, every $\eN\in\fN$ is
invariant for $\pJ$, and therefore $\eN^{\vee}\subseteq\eN\subseteq\eN^{\wedge}$, by Proposition~\ref{prop:hulls}~(i).

(i) Assume that $\pJ=\Mod(\fN,\rho)$. Then $\pJ\Alg(\fN)\subseteq\pJ$, by 
Proposition~\ref{prop:set-determined-by-subspace-system}. Moreover, $T\eN\subseteq\rho(\eN)$ for all $T\in\pJ$ and $\eN\in\fN$,
and therefore $\widetilde{\phi}_\pJ(\eN)=\eN^{\vee}\subseteq\rho(\eN)$, by Proposition~\ref{prop:hulls}~(i). To prove the opposite
implication, assume that $\pJ$ is a right ideal in $\Alg(\fN)$. Then $\fR_\pJ\subseteq\fN$ and 
$\widetilde{\phi}_\pJ(\eN)\subseteq\eN$ for every $\eN\in\fN$, as noted at the beginning of the proof. We have 
$\pJ\subseteq\Mod(\fN,\widetilde{\phi}_\pJ)$, by \eqref{eq:image-hull}. Since
$\fR_\pJ\subseteq\fN$ and $\widetilde{\phi}_\pJ=\phi_\pJ$ on $\fR_\pJ$, we also have
$\Mod(\fN,\widetilde{\phi}_\pJ)\subseteq\Mod(\fR_\pJ,\phi_\pJ)=\pJ$, by Theorem~\ref{thm:unique-regular-ss}.

(ii) Assume that $\pJ$ is of the given form. Then $AT\chi(\eN)\subseteq A\eN\subseteq\eN$ for all $A\in\Alg(\fN)$, $T\in\pJ$ and
$\eN\in\fN$. Thus, $\pJ$ is a left ideal in $\Alg(\fN)$. Moreover, if $\eN\in\fN$, then $T\chi(\eN)\subseteq\eN$ for every $T\in\pJ$, 
and therefore $\chi(\eN)\subseteq\eN^{\wedge}=\widetilde{\psi}_\pJ(\eN)$, by Proposition~\ref{prop:hulls}~(i). To prove the
opposite implication, assume that $\pJ$ is a left ideal in $\Alg(\fN)$. Then $\fL_\pJ\subseteq\fN$ and 
$\eN\subseteq\eN^\wedge=\widetilde{\psi}_\pJ(\eN)$ for every $\eN\in\fN$, as noted at the beginning of the proof. By
Proposition~\ref{prop:hulls}~(i), $T\widetilde{\psi}_\pJ(\eN)\subseteq\eN$ for all $T\in\pJ$ and $\eN\in\fN$. Let $T\in\pB(\eX)$ be 
such that $T\widetilde{\psi}_\pJ(\eN)\subseteq\eN$ for every $\eN\in\fN$, and let $\eM\in\fR_\pJ$. By \eqref{eq:fixed-points-images},
$\phi_\pJ(\eM)\in\fL_\pJ\subseteq\fN$. Since $\widetilde{\psi}_\pJ(\phi_\pJ(\eM))=\eM^{\vee\wedge}=\eM$, by \eqref{eq:right-fixed}, 
we have $T\eM=T\widetilde{\psi}_\pJ(\phi_\pJ(\eM)) \subseteq\phi_\pJ(\eM)$. By Theorem~\ref{thm:unique-regular-ss}, $T\in\pJ$.

(iii) Assume that $\pJ=\Mod(\fN,\tau)$, where $\tau(\fN)\subseteq\fN$. Then $\Alg(\fN)\subseteq\Alg(\tau(\fN))$, and therefore
$\pJ$ is a two-sided ideal in $\Alg(\fN)$, by Proposition~\ref{prop:set-determined-by-subspace-system}. To prove the opposite
implication, assume that $\pJ$ is a two-sided ideal. Then $\widetilde{\phi}_\pJ(\eN)\in\fL_\pJ\subseteq\fN$ for every $\eN\in\fN$, by
\eqref{eq:fixed-points-images}. By (i), $\pJ=\Mod(\fN,\widetilde{\phi}_\pJ)$.
\end{proof}

Related descriptions of one-sided modules over a unital algebra of operators on a Hilbert space are given in
\cite[Theorem 2.1 and Corollary 2.4]{Dong}.

Note that the conditions in (i) and (iii) in Proposition~\ref{prop:one-sided-ideals} differ only in the ranges of the mappings. In (i), 
$\rho(\eN)$ can be an arbitrary subspace of $\eN$. In (iii), $\tau(\eN)$ must belong to $\fN$. If $\pJ$ is a right ideal in $\Alg(\fN)$, 
then $\widetilde{\phi}_\pJ(\fN)=\fL_\pJ$. Indeed, $\widetilde{\phi}_\pJ(\fN)\subseteq\fL_\pJ$, by \eqref{eq:fixed-points-images}, and
$\fL_\pJ=\phi_\pJ(\fR_\pJ)\subseteq\widetilde{\phi}_\pJ(\fN)$, because $\fR_\pJ\subseteq\fN$ and $\widetilde{\phi}_\pJ$ is an extension
of $\phi_\pJ$. Hence, a reflexive right ideal $\pJ$ in $\Alg(\fN)$ is a two-sided ideal if and only if $\eN^{\vee}\in\fN$ for every
$\eN\in\fN$. For instance, let $u$ and $v$ be linearly independent vectors in $\eX$, and let $\fN=\{\{0\},[u],\eX\}$. Clearly, $\fN$ is a 
complete nest, and therefore it is reflexive. If $\pJ=\{T\in\Alg(\fN);\;\ran(T)\subseteq[v]\}$, then $Tu=0$ for every $T\in\pJ$, because 
$[u]\wedge[v]=\{0\}$. Hence, $\pJ=\Mod(\fN,\rho)$, where $\rho(\{0\})=\rho([u])=\{0\}$ and $\rho(\eX)=[v]$. By 
Proposition~\ref{prop:one-sided-ideals}~(i), $\pJ$ is a right ideal in $\Alg(\fN)$. However, it is not a two-sided ideal, because 
$\eX^{\vee}=[v]\notin\fN$. Indeed, $v\otimes\xi\in\pJ$ for every non-zero $\xi\in\eX^*$ such that $\langle u,\xi\rangle=0$.

For a nest $\fN$ on a Hilbert space, Erdos and Power \cite[Theorem 1.5]{EP} proved that every weakly closed $\Alg(\fN)$-bimodule is of 
the form $\Mod(\fN,\tau)$, where $\tau$ is a left order-continuous order homomorphism of $\fN$ into itself. Such bimodules
are reflexive, by Proposition~\ref{prop:set-determined-by-subspace-system}, and complete nests are reflexive (see
\cite[Theorem 2]{Bra}). For nests on Banach spaces, Li and Lu \cite[Theorem 2.1]{LiLu} described the weakly closed Jordan ideals (and 
showed that they are ideals). Duarte and Oliveira \cite[Theorem 2.15]{DO} described the weakly closed bimodules of the nest algebra. 
The regular subspace system describes the reflexive $\Alg(\fN)$-bimodules for an arbitrary reflexive subspace lattice $\fN$ on a Banach 
space (see also \cite[Proposition 2.6]{LiLi} and, for Hilbert spaces, \cite[Theorem 2]{Han}).

Let $\pJ$ be a reflexive 
$\Alg(\fN)$-bimodule. By \eqref{eq:modules}, $\fR_\pJ\cup\fL_\pJ\subseteq\fN$. Hence, $\widetilde{\phi}_\pJ$ is an order 
homomorphism of $\fN$ into $\fL_\pJ\subseteq\fN$, which preserves arbitrary joins, by
Proposition~\ref{prop:hulls}~(ii) and \eqref{eq:fixed-points-images}. Moreover, $\pJ\subseteq\Mod(\fN,\widetilde{\phi}_\pJ)$, by 
\eqref{eq:image-hull}. Since $\fR_\pJ\subseteq\fN$ and $\widetilde{\phi}_\pJ$ is an extension of $\phi_\pJ$, we have
$\Mod(\fN,\widetilde{\phi}_\pJ)\subseteq\Mod(\fR_\pJ,\phi_\pJ)=\pJ$, by Theorem~\ref{thm:unique-regular-ss}. Thus,
$\pJ=\Mod(\fN,\widetilde{\phi}_\pJ)$.

With the normalization $\widetilde{\phi}_\pJ$, the criterion \cite[Lemma 1.8]{EP} (see also \cite[Lemma 5]{Han}) for $\pJ$ to be an 
algebra reads $\eN^{\vee}\in\Lat(\pJ)$ for every $\eN\in\fN$. Since $\{\eN^{\vee};\;\eN\in\fN\}=\widetilde{\phi}_\pJ(\fN)=\fL_\pJ$, by 
the argument given after Proposition~\ref{prop:one-sided-ideals}, which uses only $\fR_\pJ\subseteq\fN$, this is the equivalence 
(a)$\Leftrightarrow$(d) of Theorem~\ref{thm:reflexive-space-algebra}.
Similarly, Theorem~\ref{thm:reflexive-space-algebra}~(f) gives \cite[Corollary 1.9]{EP}. Namely, if $\pJ$ is an algebra, then
it is an ideal in $\Alg(\fF)$, where $\fF=\{\eN\in\fN;\;\eN^{\vee}\subseteq\eN\}$. Indeed, $\fF\subseteq\Lat(\pJ)$, by
Proposition~\ref{prop:hulls}~(i). Moreover, $\fR_\pJ\cup\fL_\pJ\subseteq\fF$, by
Theorem~\ref{thm:reflexive-space-algebra}~(b) and~(d). Hence,
$\pJ\subseteq\Alg(\fF)\subseteq\Alg(\fR_\pJ)\cap\Alg(\fL_\pJ)$.

Let $\eH$ be a Hilbert space and let $\pA\subseteq\pB(\eH)$ be a self-adjoint algebra which contains $I$. Since $\pA$ is
self-adjoint, $\Lat(\pA)$ consists of the ranges of the orthogonal projections in the commutant $\pA'$. An operator which leaves
$Q\eH$ and $(I-Q)\eH$ invariant commutes with $Q$. By the spectral theorem, the von Neumann algebra $\pA'$ is the norm-closed
linear span of its projections. Hence, $\Alg\Lat(\pA)=\pA''$. By the double commutant theorem, $\pA''$ is the \sot-closure of
$\pA$ (see, for instance, \cite{Con}).

\begin{corollary} \label{cor:self-adjoint-ideals}
Let $\pA\subseteq\pB(\eH)$ be a self-adjoint algebra which contains $I$, and let $\pJ\subseteq\pA$ be a reflexive space. Then
$\pJ$ is a right ideal in $\pA$ if and only if there exists an orthogonal projection $P\in\pA''$ such that $\pJ=P\pA''$, and $\pJ$
is a left ideal in $\pA$ if and only if there exists an orthogonal projection $Q\in\pA''$ such that $\pJ=\pA''Q$. In both cases,
the projection is unique. Moreover, $\pJ$ is a two-sided ideal in $\pA$ if and only if there exists an orthogonal projection $P$ in
the center of $\pA''$ such that $\pJ=P\pA''$.
\end{corollary}

\begin{proof}
Since $\Lat(\pA)=\Lat\Alg\Lat(\pA)=\Lat(\pA'')$, \eqref{eq:modules} shows that $\pJ$ is a right (left) ideal in $\pA$ if
and only if it is a right (left) ideal in the von Neumann algebra $\pA''$. Moreover, $\pJ$ is closed in the weak operator topology,
because it is reflexive. Hence, the existence of the projections follows from \cite[Theorem 6.8.8]{KR}. If $P_1\pA''=P_2\pA''$ for 
orthogonal projections $P_1,P_2\in\pA''$, then $P_2P_1=P_1$ and $P_1P_2=P_2$, and therefore 
$P_1=P_{1}^{*}=(P_2P_1)^*=P_1P_2=P_2$. The uniqueness of the projection for left ideals follows in the same way. If $P$ is in the 
center of $\pA''$, then $P\pA''=\pA''P$ is a two-sided ideal in $\pA''$, and therefore in $\pA$.
\end{proof}

Let $P\in\pA''$ be an orthogonal projection. The spaces $P\pA''$ and $\pA''P$ are reflexive. Indeed, if
$T\in\Refl(P\pA'')$, then $T\in\Refl(\pA'')=\Alg\Lat(\pA'')=\pA''$ and $Tx\in[P\pA''x]\subseteq P\eH$ for every $x\in\eH$. Hence,
$T=PT\in P\pA''$. Similarly, if $T\in\Refl(\pA''P)$, then $T\in\pA''$ and $T(I-P)=0$, that is, $T=TP\in\pA''P$. By
Corollary~\ref{cor:self-adjoint-ideals}, the reflexive right (left) ideals of $\pA$ are precisely the spaces $P\pA''$ ($\pA''P$)
which are contained in $\pA$. Such an ideal contains $P$. If $\pA$ is not a von Neumann
algebra, then $\pA''\not\subseteq\pA$, and the condition $P\pA''\subseteq\pA$ is restrictive.

\begin{example} \label{ex:self-adjoint-ideals}
(i) Let $\eH$ be an infinite-dimensional Hilbert space and let $\pA=\pK(\eH)+\bC I$, where $\pK(\eH)$ is the ideal of compact
operators. Clearly, $\pA'=\bC I$ and $\pA''=\pB(\eH)$. Let $P\in\pB(\eH)$ be an orthogonal projection. If $P$ has finite rank,
then $P\pB(\eH)\subseteq\pK(\eH)$. On the other hand, if $P$ has infinite rank, then there exists an orthogonal projection 
$R\le P$ such that $R$ and $P-R$ have infinite rank. Of course, $R=PR\in P\pB(\eH)$. However, $R\notin\pA$. Indeed, if $R-\lambda I$
were compact for some $\lambda\in\bC$, then $(R-\lambda I)R=(1-\lambda)R$ and $(R-\lambda I)(I-R)=-\lambda(I-R)$ would be 
compact, which is impossible, because $R$ and $I-R$ have infinite rank. Hence, the reflexive right, respectively left, ideals of $\pA$ are the spaces $P\pB(\eH)$, respectively 
$\pB(\eH)P$, where $P$ has finite rank. Since the center of $\pB(\eH)$ is $\bC I$ and $I$ has infinite rank, $\{0\}$ is the only reflexive 
two-sided ideal of $\pA$. In particular, the ideal $\pK(\eH)$ is not reflexive.

(ii) Let $\pA=\{M_g;\;g\in C[0,1]\}$ be the algebra of multiplication operators on $L^2[0,1]$. Then $\pA''=\{M_g;\;g\in L^{\infty}[0,1]\}$. 
Its orthogonal projections are the operators $M_{1_E}$, where $1_E$ is the characteristic function of a measurable subset 
$E\subseteq[0,1]$. If $M_{1_E}\in\pA$, then $1_E$ is equal almost everywhere to a continuous function. Since $[0,1]$ is connected,
$E$ or $[0,1]\setminus E$ has measure $0$. Assume that $P\in\pA''$ is an orthogonal projection such that $P\pA''\subseteq\pA$. Then
$P\in\pA$, and therefore $P=0$ or $P=I$. Since $\pA''\not\subseteq\pA$, we have $P=0$. Hence, $\{0\}$ is the only reflexive ideal
of $\pA$, although $\pA$ has many norm-closed ideals, for instance $\{M_g;\;g\in C[0,1],\;g(t)=0\}$ for every $t\in[0,1]$.\qed
\end{example}

\section{Rank-one operators in reflexive spaces} \label{sec:rank-one-operators}

Throughout this section, let $\pS\subseteq \pB(\eX,\eY)$ be a reflexive space and let $(\fR_\pS,\phi_\pS)$ be its
regular subspace system. The hulls are taken under $\pS$. Denote by $\Rkone(\pS)$ the set of all operators in $\pS$ whose
rank is at most $1$, and let $[\![\Rkone(\pS)]\!]$ be the \sot-closed linear span of $\Rkone(\pS)$. We are interested in the
question of how large the subspace $[\![\Rkone(\pS)]\!]$ of $\pS$ is.

We extend Longstaff's definition \cite[Definition 3.1]{Lon1} as follows. For a subspace $\eV\in\fC(\eY)$, let
\begin{equation} \label{eq:V-minus}
\eV_{-}=\bigvee\{\eM\in\fR_\pS;\;\eV\not\subseteq \phi_\pS(\eM)\}\in\fC(\eX).
\end{equation}
Here, as always, $\bigvee\emptyset=\{0\}$. Since $\fR_\pS$ need not be closed under joins, the subspace $\eV_{-}$ need not
belong to $\fR_\pS$. 

\begin{lemma} \label{lem:V-minus}
For subspaces $\eV_1,\eV_2\in\fC(\eY)$ and $\eK\in\fR_\pS$, the following hold:

{\rm (i)} if $\eV_1\subseteq\eV_2$, then $(\eV_{1})_{-}\subseteq(\eV_2)_{-}$;

{\rm (ii)} $\bigl(\phi_\pS(\eK)\bigr)_{-}=\bigvee\{\eM\in\fR_\pS;\;\eK\not\subseteq\eM\}$;

{\rm (iii)} if $y\in\eY$ is non-zero, then $[y]_{-}=\bigvee\{\eM\in\fR_\pS;\; y\notin\phi_\pS(\eM)\}$.
\end{lemma}

\begin{proof}

(i) If $\eV_1\subseteq\eV_2$ and $\eM\in\fR_\pS$ is such that $\eV_1\not\subseteq\phi_\pS(\eM)$, then
$\eV_2\not\subseteq\phi_\pS(\eM)$. Hence, the family in \eqref{eq:V-minus} for $\eV_1$ is contained in the family for $\eV_2$.

(ii) By Proposition~\ref{prop:regular-map-properties}, $\phi_\pS(\eK)\subseteq\phi_\pS(\eM)$ if and only if
$\eK\subseteq\eM$, for every $\eM\in\fR_\pS$. Hence, 
$\bigl(\phi_\pS(\eK)\bigr)_{-}=\bigvee\{\eM\in\fR_\pS;\;\phi_\pS(\eK)\not\subseteq\phi_\pS(\eM)\}=
\bigvee\{\eM\in\fR_\pS;\;\eK\not\subseteq\eM\}$.

(iii) This holds, because $[y]\subseteq\phi_\pS(\eM)$ if and only if $y\in\phi_\pS(\eM)$.
\end{proof}

If $\pS=\Alg(\fL)$, where $\fL$ is a reflexive subspace lattice, then $\fR_\pS=\fL$ and $\phi_\pS=\iota$, by
Proposition~\ref{prop:subspace-lattice-regular} and Theorem~\ref{thm:unique-regular-ss}. By Lemma~\ref{lem:V-minus}~(ii),
if $\eK\in\fL$, then $\eK_{-}$ is exactly the subspace introduced in \cite[Definition 3.1]{Lon1}. For $y\in\eY$, denote
$$\fR_{\pS}^{[y]}=\{\eM\in\fR_\pS;\;y\in\phi_\pS(\eM)\}.$$ 
The following theorem extends Ringrose's Lemma (see \cite[Lemma 3.3]{Rin1}) and Longstaff's description of the rank-one operators of 
a reflexive algebra (see \cite[Lemma 3.1]{Lon1}, and \cite[Lemma 2.1]{Lam}, \cite[Lemma 3]{Bra} for Banach spaces) to reflexive spaces 
of operators (for Hilbert spaces, see \cite[Lemma 6.2]{Erd} and, for one-sided modules, \cite[Lemma 2.6]{Dong}).

\begin{theorem} \label{thm:ringrose-lemma}
Let $y\in\eY$ and $\xi\in\eX^{*}$ be non-zero. The rank-one operator $y\otimes\xi$ belongs to $\Rkone(\pS)$ if and only if there exists 
a subspace $\eV\in\fC(\eY)$ such that $y\in\eV$ and $\xi\in\eV_{-}^{\perp}$. Moreover, if $y\otimes\xi\in\Rkone(\pS)$,
then $\eV$ can be chosen in the subspace lattice generated by $\fL_\pS$.
\end{theorem}

\begin{proof}
Assume that there exists $\eV\in\fC(\eY)$ such that $y\in\eV$ and $\xi\in\eV_{-}^{\perp}$. Let $\eM\in\fR_\pS$ be arbitrary. 
If $\eV\subseteq\phi_\pS(\eM)$, then $(y\otimes\xi)\eM\subseteq[y]\subseteq\phi_\pS(\eM)$. On the other hand, if 
$\eV\not\subseteq\phi_\pS(\eM)$, then $\eM\subseteq \eV_{-}$, by \eqref{eq:V-minus}. Hence, $\eM$ is annihilated by $\xi$, 
and therefore $(y\otimes\xi)\eM=\{0\}\subseteq\phi_\pS(\eM)$. In both cases, $(y\otimes\xi)\eM\subseteq\phi_\pS(\eM)$. Thus,
$y\otimes\xi\in\Mod(\fR_\pS,\phi_\pS)=\pS$, by Theorem~\ref{thm:unique-regular-ss}.

To prove the opposite implication, assume that $y\otimes\xi\in\pS$. The family $\fR_{\pS}^{[y]}$ contains $\eX$, because 
$\phi_\pS(\eX)=\eX^{\vee}$ contains $\ran(y\otimes\xi)=[y]$. Let
$$\eV=\bigwedge\{\phi_\pS(\eM);\;\eM\in\fR_{\pS}^{[y]}\}\in\fC(\eY).$$
Clearly, $y\in\eV$, and $\eV$ belongs to the subspace lattice generated by $\fL_\pS$. If $\eM\in\fR_\pS$ is such that
$\eV\not\subseteq\phi_\pS(\eM)$, then $y\notin\phi_\pS(\eM)$. Indeed, if $y\in \phi_\pS(\eM)$, then $\eM\in\fR_{\pS}^{[y]}$, and 
therefore $\eV\subseteq\phi_\pS(\eM)$, by the definition of $\eV$. Since $y\otimes\xi\in\pS$, we have 
$\langle x,\xi\rangle y=(y\otimes\xi)x\in\phi_\pS(\eM)$ for every $x\in\eM$. However, $y\notin\phi_\pS(\eM)$. Hence,
$\langle x,\xi\rangle=0$ for every $x\in\eM$, that is, $\xi\in\eM^{\perp}$. We conclude that
$\xi\in\bigl(\bigvee\{\eM\in\fR_\pS;\;\eV\not\subseteq\phi_\pS(\eM)\}\bigr)^\perp=\eV_{-}^{\perp}$, by \eqref{eq:V-minus}.
\end{proof}

Although the subspace $\eV$ constructed in the proof of Theorem~\ref{thm:ringrose-lemma} is the natural one, the
criterion may always be tested on the one-dimensional subspace $[y]$.

\begin{corollary} \label{cor:rank-one-effective}
Let $y\in\eY$ and $\xi\in\eX^{*}$ be non-zero. Then $y\otimes\xi\in\Rkone(\pS)$ if and only if $\xi\in[y]_{-}^{\perp}$.
\end{corollary}

\begin{proof}
Assume that $\xi\in[y]_{-}^{\perp}$. Then $\eV=[y]$ satisfies the condition of Theorem~\ref{thm:ringrose-lemma}, and
therefore $y\otimes\xi\in\Rkone(\pS)$. To prove the opposite implication, assume that $y\otimes\xi\in\Rkone(\pS)$. By
Theorem~\ref{thm:ringrose-lemma}, there exists $\eV\in\fC(\eY)$ such that $y\in\eV$ and $\xi\in\eV_{-}^{\perp}$. Since
$[y]\subseteq\eV$, Lemma~\ref{lem:V-minus}~(i) gives $[y]_{-}\subseteq\eV_{-}$. Hence,
$\xi\in\eV_{-}^{\perp}\subseteq[y]_{-}^{\perp}$.
\end{proof}

For Hilbert spaces, compare Corollary~\ref{cor:rank-one-effective} with \cite[Lemma 6.2 (ii)]{Erd}. If $\pS=\Alg(\fL)$ for a
subspace lattice $\fL$, then Corollary~\ref{cor:rank-one-effective} is \cite[Corollary 1]{Bra}.

Denote by $\pF(\eY,\eX)$ the space of all finite-rank operators from $\eY$ into $\eX$. For $T\in\pB(\eX,\eY)$ and
$R=\sum_{j=1}^{n}x_j\otimes\eta_j\in\pF(\eY,\eX)$, where $x_j\in\eX$ and $\eta_j\in\eY^{*}$, let
\begin{equation} \label{eq:trace-pairing}
\Tr(TR)=\sum_{j=1}^{n}\langle Tx_j,\eta_j\rangle .
\end{equation}
Every \sot-continuous linear functional on $\pB(\eX,\eY)$ is of the form $T\mapsto\Tr(TR)$ for some
$R\in\pF(\eY,\eX)$. Indeed, let $f$ be a \sot-continuous linear functional on $\pB(\eX,\eY)$. Since the strong operator
topology is defined by the seminorms $T\mapsto\|Tx\|$ $(x\in\eX)$, there exist vectors $x_1,\dots,x_n\in\eX$ and $C>0$ such that
$|f(T)|\le C\max_j\|Tx_j\|$ for every $T\in\pB(\eX,\eY)$. Hence, $g(Tx_1,\dots,Tx_n)=f(T)$ defines a bounded linear functional
$g$ on a subspace of $\eY^n$, where $\eY^n$ is equipped with the maximum norm. By the Hahn--Banach theorem, $g$ extends to
$\eY^n$. Therefore, there exist $\eta_1,\dots,\eta_n\in\eY^*$ such that $f(T)=\sum_{j=1}^n\langle Tx_j,\eta_j\rangle=\Tr(TR)$, 
where $R=\sum_{j=1}^n x_j\otimes\eta_j$. For a non-empty set $\pV\subseteq\pB(\eX,\eY)$, denote by
$$\pV_{\perp}=\{R\in\pF(\eY,\eX);\;\Tr(TR)=0\;\text{for every}\;T\in\pV\}$$
the pre-annihilator of $\pV$ in $\pF(\eY,\eX)$.

\begin{proposition} \label{prop:rank-one-duality}
The following assertions hold for a reflexive space $\pS\subseteq\pB(\eX,\eY)$:

{\rm (i)} $T\in\pB(\eX,\eY)$ belongs to $[\![\Rkone(\pS)]\!]$ if and only if $\Tr(TR)=0$ for every $R\in\Rkone(\pS)_{\perp}$;

{\rm (ii)} $\Rkone(\pS)_{\perp}=\{R\in\pF(\eY,\eX);\;Ry\in[y]_{-}\;\;\text{for every}\;\;y\in\eY\}$;

{\rm (iii)} $\pS=[\![\Rkone(\pS)]\!]$ if and only if $\Rkone(\pS)_{\perp}=\pS_{\perp}$.
\end{proposition}

\begin{proof}
(i) By the Hahn--Banach theorem, applied to the \sot-closed subspace $[\![\Rkone(\pS)]\!]$, an operator $T$ belongs to
$[\![\Rkone(\pS)]\!]$ if and only if every \sot-continuous linear functional which vanishes on $\Rkone(\pS)$ vanishes at $T$.
By the representation of \sot-continuous linear functionals given before the proposition, this holds if and only if 
$\Tr(TR)=0$ for every $R\in\Rkone(\pS)_{\perp}$.

(ii) Let $R=\sum_{j=1}^{n}x_j\otimes\eta_j\in\pF(\eY,\eX)$ be arbitrary. For $y\in\eY$ and $\xi\in\eX^{*}$, we have 
$\Tr((y\otimes\xi)R)=\sum_{j=1}^{n}\langle x_j,\xi\rangle\langle y,\eta_j\rangle=\langle Ry,\xi\rangle$. If $y$ and $\xi$ are 
non-zero, then $y\otimes\xi\in\pS$ if and only if $\xi\in[y]_{-}^{\perp}$, by Corollary~\ref{cor:rank-one-effective}. Since the non-zero 
operators in $\Rkone(\pS)$ are of the form $y\otimes\xi$, the operator $R$ belongs to $\Rkone(\pS)_{\perp}$ if and only if 
$\langle Ry,\xi\rangle=0$ for every non-zero $y\in\eY$ and every $\xi\in[y]_{-}^{\perp}$. By the Hahn--Banach theorem, this holds if 
and only if $Ry\in[y]_{-}$ for every non-zero $y\in\eY$. Since $R0=0$, this proves (ii).

(iii) Since $\Rkone(\pS)\subseteq\pS$ and $\pS$ is \sot-closed, we have $[\![\Rkone(\pS)]\!]\subseteq\pS$ and
$\pS_{\perp}\subseteq\Rkone(\pS)_{\perp}$. Hence, $\pS=[\![\Rkone(\pS)]\!]$ if and only if $\pS\subseteq[\![\Rkone(\pS)]\!]$. By (i), this 
holds if and only if $\Tr(SR)=0$ for all $S\in\pS$ and $R\in\Rkone(\pS)_{\perp}$, that is, if and only if 
$\Rkone(\pS)_{\perp}\subseteq\pS_{\perp}$.
\end{proof}

For Hilbert spaces, related duality results are \cite[Theorems 9.2 and 9.4]{Erd}.
We note that the equality $\pS=[\![\Rkone(\pS)]\!]$ is a strong condition. By Corollary~\ref{cor:rank-one-sot-dense}
below, $\pS=[\![\Rkone(\pS)]\!]$ implies that $(\fR_\pS,\phi_\pS)$ is strongly reflexive. The converse fails already for reflexive algebras. 
Argyros, Lambrou and Longstaff \cite[Addendum, p.~93]{ALL}, using an example of Larson and Wogen \cite{LW}, found a strongly
reflexive atomic Boolean subspace lattice $\fL$ on a separable Hilbert space (atomic Boolean subspace lattices are completely
distributive, and therefore strongly reflexive) such that $\Alg(\fL)\ne[\![\Rkone(\Alg(\fL))]\!]$.
The converse holds for nest algebras \cite{Erd1968} (see \cite{Span} for Banach spaces) and for algebras of completely
distributive commutative subspace lattices on separable Hilbert spaces \cite{LaurieLongstaff} (see also \cite[Theorem 9.7]{Erd}).

\begin{corollary} \label{cor:rank-one-old-form}
Let $y\in\eY$ and $\xi\in\eX^{*}$ be non-zero. If the family $\fR_{\pS}^{[y]}$ has a least element $\eM_y$, then 
$y\otimes\xi\in\Rkone(\pS)$ if and only if $\xi\in\bigl(\phi_\pS(\eM_y)\bigr)_{-}^{\perp}$.
\end{corollary}

\begin{proof}
Assume that the family $\fR_{\pS}^{[y]}$ has a least element $\eM_y$. If $\eM\in\fR_\pS$, then $y\in\phi_\pS(\eM)$ if and only if 
$\eM\in\fR_{\pS}^{[y]}$, that is, if and only if $\eM_y\subseteq\eM$. Since, by Lemma~\ref{lem:V-minus}~(iii) and (ii), 
$[y]_{-}=\bigvee\{\eM\in\fR_\pS;\;y\notin\phi_\pS(\eM)\}$ and 
$\bigl(\phi_\pS(\eM_y)\bigr)_{-}=\bigvee\{\eM\in\fR_\pS;\;\eM_y\not\subseteq\eM\}$, we see that 
$[y]_{-}=\bigl(\phi_\pS(\eM_y)\bigr)_{-}$. Hence, the assertion follows from Corollary~\ref{cor:rank-one-effective}.
\end{proof}

If $\pS=\Alg(\fL)$ for a reflexive subspace lattice $\fL$, then $\fR_{\pS}^{[y]}=\{\eM\in\fL;\; y\in\eM\}$ has the least
element $\bigwedge\fR_{\pS}^{[y]}$, because $\fL$ is closed under meets. Hence, Corollary~\ref{cor:rank-one-old-form}
applies to every $y$, and it returns the classical statement: a non-zero rank-one operator $y\otimes\xi$ belongs to
$\Alg(\fL)$ if and only if there exists $\eM\in\fL$ such that $y\in\eM$ and $\xi\in\eM_{-}^{\perp}$ (see \cite[Lemma 3.1]{Lon1}
and \cite[Lemma 3]{Bra}).

\begin{example} \label{ex:pendulum-up-down}
Let $\eM_1,\eM_2\in\fC(\eX)$ be non-zero subspaces such that $\eM_1\wedge\eM_2=\{0\}$, and let $\eN_1,\eN_2\in\fC(\eY)$ be
subspaces such that $\eN_1\ne\eY\ne\eN_2$ and $\eN_1\vee\eN_2=\eY$. Put $\pS=\Mod(\fM,\phi)$, where $\fM=\{\eM_1,\eM_2\}$ 
and $\phi(\eM_i)=\eN_i$ $(i=1,2)$. In what follows, $\{i,j\}=\{1,2\}$. Note that $\eM_i\ne\eX$, because 
$\eM_i\wedge\eM_j=\{0\}\ne\eM_j$, and $\eN_i\not\subseteq\eN_j$, because $\eN_i\vee\eN_j=\eY\ne\eN_j$.

{\em The regular subspace system.} Let $\eK\in\fC(\eX)$. If $\eK\subseteq\eM_i$, then $\eK^{\vee}\subseteq\eN_i$. Assume now that
$\eK\not\subseteq\eM_j$. By the Hahn--Banach theorem, there exist $x\in\eK$ and $\xi\in\eM_j^{\perp}$ such that 
$\langle x,\xi\rangle=1$. For every $y\in\eN_i$, the operator $y\otimes\xi$ annihilates $\eM_j$ and maps $\eM_i$ into 
$[y]\subseteq\eN_i$. Hence, $y\otimes\xi\in\pS$, and therefore $y=(y\otimes\xi)x\in\eK^{\vee}$. We conclude that 
$\eN_i\subseteq\eK^{\vee}$ whenever $\eK\not\subseteq\eM_j$. Since $\{0\}^{\vee}=\{0\}$, $\eM_1\wedge\eM_2=\{0\}$ and 
$\eN_1\vee\eN_2=\eY$, it follows that
\begin{equation} \label{eq:example-image-hull}
\eK^{\vee}=
\begin{cases}
\{0\}, & \eK=\{0\},\\
\eN_i, & \{0\}\ne\eK\subseteq\eM_i,\\
\eY, & \eK\not\subseteq\eM_1\;\text{and}\;\eK\not\subseteq\eM_2.
\end{cases}
\end{equation}
By \eqref{eq:image-preimage-inclusions}, $\eL^{\wedge}$ is the largest subspace $\eK$ such that $\eK^{\vee}\subseteq\eL$. Since
$\eN_j\not\subseteq\eN_i$, \eqref{eq:example-image-hull} gives $\{0\}^{\wedge}=\{0\}$, $\eN_i^{\wedge}=\eM_i$ and
$\eY^{\wedge}=\eX$. By \eqref{eq:fixed-points-images},
$$\fR_\pS=\big\{\{0\},\eM_1,\eM_2,\eX\big\},\qquad \fL_\pS=\big\{\{0\},\eN_1,\eN_2,\eY\big\},\qquad
\phi_\pS(\eM_i)=\eN_i.$$
If $\eN_1\wedge\eN_2\ne\{0\}$, then $\eN_1\wedge\eN_2\notin\fL_\pS$. Similarly, $\eM_1\vee\eM_2\notin\fR_\pS$ whenever
$\eM_1\vee\eM_2\ne\eX$. Thus, the inclusions in \eqref{eq:join-newjoin-inclusion} can be proper. Since $\phi_\pS(\{0\})=\{0\}$ and
$\phi_\pS(\eX)=\eY$, \eqref{eq:V-minus} shows that, for every $\eV\in\fC(\eY)$, the subspace $\eV_{-}$ is the join of those $\eM_i$
for which $\eV\not\subseteq\eN_i$. Hence,
\begin{equation} \label{eq:example-V-minus}
\eV_{-}=
\begin{cases}
\{0\}, & \eV\subseteq\eN_1\;\text{and}\;\eV\subseteq\eN_2,\\
\eM_1, & \eV\not\subseteq\eN_1\;\text{and}\;\eV\subseteq\eN_2,\\
\eM_2, & \eV\subseteq\eN_1\;\text{and}\;\eV\not\subseteq\eN_2,\\
\eM_1\vee\eM_2, & \eV\not\subseteq\eN_1\;\text{and}\;\eV\not\subseteq\eN_2.
\end{cases}
\end{equation}

{\em Density of rank-one operators.} We shall show that $\pS=[\![\Rkone(\pS)]\!]$. Let $R\in\Rkone(\pS)_{\perp}$. By
Proposition~\ref{prop:rank-one-duality}~(ii) and \eqref{eq:example-V-minus}, $R\eN_1\subseteq\eM_2$ and 
$R\eN_2\subseteq\eM_1$. Since $R$ has finite rank and $\eN_1+\eN_2$ is dense in $\eY$, we have 
$\ran(R)=R(\eN_1+\eN_2)\subseteq\eM_1+\eM_2$. If $S\in\pS$, then $RS\eM_i\subseteq\eM_j$ and 
$\ran(RS)\subseteq\eM_1+\eM_2$. Since $\eM_1\wedge\eM_2=\{0\}$, every $x\in\ran(RS)$ is uniquely of the form $x=x_1+x_2$, 
where $x_i\in\eM_i$. Denote by $\eW_i$ the linear span of these components $x_i$ $(x\in\ran(RS))$. The space 
$\eW=\eW_1\oplus\eW_2$ is a finite-dimensional subspace of $\eX$ which contains $\ran(RS)$. By the uniqueness of the
decomposition, $\eM_j\wedge\eW=\eW_j$, and therefore $RS\eW_i\subseteq\eW_j$. Hence, the matrix of $(RS)|_{\eW}$ with respect 
to $\eW=\eW_1\oplus\eW_2$ has zero diagonal blocks. Since $\ran(RS)\subseteq\eW$, we have $\Tr(RS)=\Tr((RS)|_{\eW})=0$. 
By \eqref{eq:trace-pairing}, $\Tr(SR)=\Tr(RS)=0$. Since $S\in\pS$ and $R\in\Rkone(\pS)_{\perp}$ are arbitrary, we have
$\Rkone(\pS)_{\perp}\subseteq\pS_{\perp}$. The opposite inclusion holds, because $\Rkone(\pS)\subseteq\pS$. Hence,
Proposition~\ref{prop:rank-one-duality}~(iii) gives $\pS=[\![\Rkone(\pS)]\!]$.\qed
\end{example}

Following \cite{Lon1}, we associate with each $\eU\in\fC(\eX)$ the subspace
\begin{equation} \label{eq:U-star}
\eU_{*}=\bigwedge\big\{\big(\eM^{\vee}\big)_{-};\;\eM\in\fC(\eX)\;\text{and}\;
\eM^{\vee}\not\subseteq\eU^{\vee}\big\}.
\end{equation}
We will also use the subspace
\begin{equation} \label{eq:U-sharp}
\eU^{\sharp}=\bigwedge\big\{\eV_{-};\;\eV\in\fC(\eY)\;\text{and}\;\eV\not\subseteq\eU^{\vee}\big\}.
\end{equation}
Since $\eM^{\vee}=(\eM^{\vee\wedge})^{\vee}$ and $\eM^{\vee\wedge}\in\fR_\pS$ for every
$\eM\in\fC(\eX)$, by \eqref{eq:idempotent} and \eqref{eq:fixed-points-images}, the subspace $\eM$ in \eqref{eq:U-star} may
run over $\fR_\pS$ only. Similarly, $\eU^{\vee}=(\eU^{\vee\wedge})^{\vee}$ gives $\eU_{*}=(\eU^{\vee\wedge})_{*}$ and
$\eU^{\sharp}=(\eU^{\vee\wedge})^{\sharp}$. Hence, it is enough to consider these subspaces for $\eU\in\fR_\pS$. If $\pS$ is
a reflexive unital algebra, then $\fR_\pS=\Lat(\pS)$ and $\phi_\pS=\iota$, by Proposition~\ref{prop:subspace-lattice-regular}
and Theorem~\ref{thm:unique-regular-ss}. In this case, \eqref{eq:U-star} is the same as \cite[Definition 3.3]{Lon1} for every
$\eU\in\Lat(\pS)$.

\begin{lemma} \label{lem:sharp-one-dimensional}
For every $\eU\in\fC(\eX)$, we have $\eU^{\sharp}=\bigwedge\big\{[y]_{-};\;y\in\eY\;\text{and}\;
[y]\not\subseteq\eU^{\vee}\big\}$.
\end{lemma}

\begin{proof}
The inclusion ``$\subseteq$'' holds, because the family on the right-hand side is contained in the family in
\eqref{eq:U-sharp}. To prove the opposite inclusion, let $\eV\in\fC(\eY)$ be an arbitrary subspace such that
$\eV\not\subseteq\eU^{\vee}$. Let $y_0\in\eV$ be such that $y_0\notin\eU^{\vee}$. Since $[y_0]\not\subseteq\eU^{\vee}$,
the subspace $[y_0]_{-}$ belongs to the family on the right-hand side. Hence,
$\bigwedge\big\{[y]_{-};\;y\in\eY\;\text{and}\;[y]\not\subseteq\eU^{\vee}\big\}\subseteq [y_0]_{-}$. Moreover, since
$[y_0]\subseteq\eV$, we have $[y_0]_{-}\subseteq\eV_{-}$, by Lemma~\ref{lem:V-minus}~(i). Thus,
$\bigwedge\big\{[y]_{-};\;y\in\eY\;\text{and}\;[y]\not\subseteq\eU^{\vee}\big\}\subseteq \eV_{-}$ for every
$\eV\in\fC(\eY)$ such that $\eV\not\subseteq\eU^{\vee}$. By \eqref{eq:U-sharp}, this meet is contained in $\eU^{\sharp}$.
\end{proof}

\begin{lemma} \label{lem:sharp-star}
If $\eK\in\fR_\pS$, then $\eK\subseteq\eK^{\sharp}\subseteq\eK_{*}$. Moreover, if, 
for every non-zero $y\in\eX^{\vee}$, the family $\fR_{\pS}^{[y]}$ has a least element, then $\eK^{\sharp}=\eK_{*}$ for every 
$\eK\in\fR_\pS$.
\end{lemma}

\begin{proof}
Let $\eK\in\fR_\pS$. If $\eV\in\fC(\eY)$ and $\eV\not\subseteq\eK^{\vee}=\phi_\pS(\eK)$, then $\eK\subseteq\eV_{-}$, by
\eqref{eq:V-minus}. Hence, $\eK\subseteq\eK^{\sharp}$, by \eqref{eq:U-sharp}.

Recall that the subspace $\eM$ in \eqref{eq:U-star} may run over $\fR_\pS$ only. Since $\eM^{\vee}=\phi_\pS(\eM)$ for every 
$\eM\in\fR_\pS$, this gives
\begin{equation} \label{eq:K-star}
\eK_{*}=\bigwedge\big\{\big(\phi_\pS(\eM)\big)_{-};\;\eM\in\fR_\pS\;\text{and}\;\phi_\pS(\eM)\not\subseteq\phi_\pS(\eK)\big\}.
\end{equation}
If $\eM\in\fR_\pS$ and $\phi_\pS(\eM)\not\subseteq\phi_\pS(\eK)$, then there exists
$y\in\phi_\pS(\eM)\setminus\phi_\pS(\eK)$. Since $[y]\subseteq\phi_\pS(\eM)$, we have
$[y]_{-}\subseteq\bigl(\phi_\pS(\eM)\bigr)_{-}$, by Lemma~\ref{lem:V-minus}~(i). Moreover, $\eK^{\sharp}\subseteq[y]_{-}$, by 
\eqref{eq:U-sharp}, because $[y]\not\subseteq\phi_\pS(\eK)$. Thus, $\eK^{\sharp}\subseteq\bigl(\phi_\pS(\eM)\bigr)_{-}$ for every
$\eM\in\fR_\pS$ such that $\phi_\pS(\eM)\not\subseteq\phi_\pS(\eK)$. By \eqref{eq:K-star}, $\eK^{\sharp}\subseteq\eK_{*}$.

Assume now that, for every non-zero $y\in\eX^{\vee}$, the family $\fR_{\pS}^{[y]}$ has a least element. By
Lemma~\ref{lem:sharp-one-dimensional}, it is enough to show that $\eK_{*}\subseteq[y]_{-}$ for every
$y\in\eY\setminus\phi_\pS(\eK)$. If $y\notin\eX^{\vee}$, then $[y]\not\subseteq\phi_\pS(\eX)$, and therefore $\eX$ belongs to
the family in \eqref{eq:V-minus} for $\eV=[y]$. This gives $[y]_{-}=\eX\supseteq\eK_{*}$. If $y\in\eX^{\vee}$, then, since
$y\ne0$, the family $\fR_{\pS}^{[y]}$ has a least element $\eM_y$. Since $\eM_y\in\fR_{\pS}^{[y]}$, we have
$y\in\phi_\pS(\eM_y)$. Together with $y\notin\phi_\pS(\eK)$, this gives $\phi_\pS(\eM_y)\not\subseteq\phi_\pS(\eK)$. Hence, 
$\eK_{*}\subseteq\bigl(\phi_\pS(\eM_y)\bigr)_{-}$, by \eqref{eq:K-star}. By Lemma~\ref{lem:V-minus}~(ii) and~(iii),
$$\bigl(\phi_\pS(\eM_y)\bigr)_{-}=\bigvee\{\eM\in\fR_\pS;\;\eM_y\not\subseteq\eM\}\qquad\text{and}\qquad
[y]_{-}=\bigvee\{\eM\in\fR_\pS;\;y\notin\phi_\pS(\eM)\}.$$
For $\eM\in\fR_\pS$, we have $y\notin\phi_\pS(\eM)$ if and only if $\eM\notin\fR_{\pS}^{[y]}$, that is, if and only if
$\eM_y\not\subseteq\eM$. Thus, the two joins are equal, and $\eK_{*}\subseteq[y]_{-}$.
\end{proof}

The hypothesis in the second part of Lemma~\ref{lem:sharp-star} concerns the families $\fR_{\pS}^{[y]}$, one for each
vector $y$. The next proposition gives a sufficient condition which depends only on the family $\fL_\pS$. For instance, it
holds if $\pS=\Alg(\fL)$ for a reflexive subspace lattice $\fL$, because then $\fL_\pS=\fL$ is closed under meets.

\begin{proposition} \label{prop:meet-preserving}
The following assertions are equivalent:

{\rm (a)} $\fL_\pS$ is closed under the meets of all non-empty subfamilies;

{\rm (b)} $\bigsqcap_{j\in J}\eN_j=\bigwedge_{j\in J}\eN_j$ for every non-empty family
$\{\eN_j;\; j\in J\}\subseteq\fL_\pS$;

{\rm (c)} $\phi_\pS\big(\bigwedge_{j\in J}\eM_j\big)=\bigwedge_{j\in J}\phi_\pS(\eM_j)$ for every non-empty family
$\{\eM_j;\; j\in J\}\subseteq\fR_\pS$.

\noindent
If these assertions hold, then, for every non-zero $y\in\eX^{\vee}$, the family $\fR_{\pS}^{[y]}$ has a least element,
and $\eK^{\sharp}=\eK_{*}$ for every $\eK\in\fR_\pS$.
\end{proposition}

\begin{proof}
Let $\{\eN_j;\; j\in J\}\subseteq\fL_\pS$ be a non-empty family. By \eqref{eq:new-meet} and
\eqref{eq:join-meet-preimage-hull},
$$\bigsqcap_{j\in J}\eN_j=\Big(\bigwedge_{j\in J}\eN_{j}^{\wedge}\Big)^{\vee}=\Big(\bigwedge_{j\in J}\eN_{j}\Big)^{\wedge\vee}.$$
By \eqref{eq:regular-family}, $\eL^{\wedge\vee}=\eL$ if and only if $\eL\in\fL_\pS$. Hence, $\bigsqcap_{j}\eN_j=\bigwedge_{j}\eN_j$ if 
and only if $\bigwedge_{j}\eN_j\in\fL_\pS$. This proves that (a) and (b) are equivalent. By \eqref{eq:regular-map-meet-join-preserving} 
and Proposition~\ref{prop:regular-map-properties}, assertions (b) and (c) are equivalent.

Assume that (c) holds. If $y\in\eX^{\vee}$ is non-zero, then $\eX\in\fR_{\pS}^{[y]}$. By Proposition~\ref{prop:mixed-lattices}~(ii), the 
subspace $\eM_y=\bigwedge\fR_{\pS}^{[y]}$ belongs to $\fR_\pS$. By (c), 
$\phi_\pS(\eM_y)=\bigwedge\{\phi_\pS(\eM);\;\eM\in\fR_{\pS}^{[y]}\},$ and this subspace contains $y$. Hence, 
$\eM_y\in\fR_{\pS}^{[y]}$, and $\eM_y$ is the least element of $\fR_{\pS}^{[y]}$. The last assertion follows from 
Lemma~\ref{lem:sharp-star}.
\end{proof}

By \cite[Definition 4.2]{Lon1}, a subspace lattice $\fL\subseteq \fC(\eX)$ is said to be {\em strongly reflexive} if
$\eK_{*}=\eK$ for every $\eK\in\fL$. Longstaff has proved that $\fL$ is strongly reflexive if and only if it is
{\em completely distributive} \cite[Theorem 5.2]{Lon1}. We say that the regular subspace
system $(\fR_\pS,\phi_\pS)$ of a reflexive space $\pS$ is {\em strongly reflexive} if $\eK^{\sharp}=\eK$ for every
$\eK\in\fR_\pS$ (for subspace maps on Hilbert spaces, a related notion is defined in \cite[\S8]{Erd}).
By Lemma~\ref{lem:sharp-star}, this is implied by the equalities $\eK_{*}=\eK$ $(\eK\in\fR_\pS)$, and it is
equivalent to them whenever every family $\fR_{\pS}^{[y]}$ has a least element. In particular, for $\pS=\Alg(\fL)$, the
two notions agree with Longstaff's.

\begin{theorem} \label{thm:rank-one-sot-dense-strongly-reflexive}
If $\pS=\Refl(\Rkone(\pS))$, then the regular subspace system $(\fR_\pS,\phi_\pS)$ is strongly reflexive, that is,
$\eK=\bigwedge\big\{\eV_{-};\;\eV\in\fC(\eY)\;\text{and}\;\eV\not\subseteq\phi_\pS(\eK)\big\}$ for every $\eK\in\fR_\pS$.
\end{theorem}

\begin{proof}
Let $\eK\in\fR_\pS$. By Lemma~\ref{lem:sharp-star}, it suffices to prove that $\eK^{\sharp}\subseteq\eK$.

Let $y\otimes\xi\in\pS$, where $y\in\eY$ and $\xi\in\eX^*$ are non-zero, and let $x\in\eK^{\sharp}$ be arbitrary. We claim that
$(y\otimes\xi)x\in\phi_\pS(\eK)$. Of course this holds if $y\in\phi_\pS(\eK)$. On the other hand, if $y\notin\phi_\pS(\eK)$, then 
$\eK^{\sharp}\subseteq [y]_{-}$, by \eqref{eq:U-sharp}, and $\xi\in [y]_{-}^{\perp}$, by
Corollary~\ref{cor:rank-one-effective}. Hence, $\langle x,\xi\rangle=0$, and therefore $(y\otimes\xi)x=0\in\phi_\pS(\eK)$. This proves
the claim.

Since $\phi_\pS(\eK)$ is a subspace, the claim gives $F\eK^{\sharp}\subseteq\phi_\pS(\eK)$ for every operator $F$ in the linear
span of $\Rkone(\pS)$. Let $T\in\pS=\Refl(\Rkone(\pS))$ and $x\in\eK^{\sharp}$. By the definition of the reflexive cover,
for every $\varepsilon>0$, there exists $F$ in the linear span of $\Rkone(\pS)$ such that $\|Tx-Fx\|<\varepsilon$. Since
$Fx\in\phi_\pS(\eK)$ and $\phi_\pS(\eK)$ is closed, we have $Tx\in\phi_\pS(\eK)$. Thus, $T\eK^{\sharp}\subseteq\phi_\pS(\eK)$ for
every $T\in\pS$. By Proposition~\ref{prop:hulls}~(i), $\phi_\pS(\eK)^{\wedge}$ is the largest subspace of $\eX$ which is mapped into
$\phi_\pS(\eK)$ by every $T\in\pS$. Since $\phi_\pS(\eK)^{\wedge}=\psi_\pS(\phi_\pS(\eK))=\eK$, by
Proposition~\ref{prop:regular-map-properties}, we conclude that $\eK^{\sharp}\subseteq\eK$.
\end{proof}

\begin{corollary} \label{cor:rank-one-sot-dense}
If $\pS=[\![\Rkone(\pS)]\!]$, then the regular subspace system $(\fR_\pS,\phi_\pS)$ is strongly reflexive.
\end{corollary}

\begin{proof}
Since $\Refl(\Rkone(\pS))$ is a \sot-closed subspace which contains $\Rkone(\pS)$, we have
$[\![\Rkone(\pS)]\!]\subseteq\Refl(\Rkone(\pS))\subseteq\pS$. Hence, the equality $\pS=[\![\Rkone(\pS)]\!]$ implies
$\pS=\Refl(\Rkone(\pS))$, and the assertion follows from Theorem~\ref{thm:rank-one-sot-dense-strongly-reflexive}.
\end{proof}

For Hilbert spaces, related results are \cite[Theorem 8.1 and Corollaries 8.2, 8.3]{Erd} and \cite[Theorem 3.7]{Dong}.
If $\pS=\Alg(\fL)$, then $\pS=\Refl(\Rkone(\pS))$ if and only if $\fL$ is completely distributive \cite[Theorem 3.1]{Lam},
that is, strongly reflexive \cite[Theorem 5.2]{Lon1}.

The following corollary gives a class of reflexive spaces $\pS$ such that $\pS=\Refl(\Rkone(\pS))$. Its proof
follows \cite[Proposition 2.5]{LiLi}.

\begin{corollary} \label{cor:right-module-cd}
Let $\fL_1\subseteq\fC(\eX)$ and $\fL_2\subseteq\fC(\eY)$ be completely distributive subspace lattices. If $\pS$ is a right
$\Alg(\fL_1)$-module or a left $\Alg(\fL_2)$-module, then $\pS=\Refl(\Rkone(\pS))$. Hence, in this case, the regular subspace
system $(\fR_\pS,\phi_\pS)$ is strongly reflexive.
\end{corollary}

\begin{proof}
Recall that a completely distributive subspace lattice is strongly reflexive, by \cite[Theorem 5.2]{Lon1}. Hence,
\cite[Theorem 3.1]{Lam}, applied to the identity operators, gives $x\in\big[\Rkone(\Alg(\fL_1))x\big]$ for every $x\in\eX$ and
$y\in\big[\Rkone(\Alg(\fL_2))y\big]$ for every $y\in\eY$.

Let $T\in\pS$ be arbitrary. Assume that $\pS$ is a right $\Alg(\fL_1)$-module. If $F\in\Rkone(\Alg(\fL_1))$, then $TF\in\pS$ is of rank at 
most $1$, that is, $TF\in\Rkone(\pS)$. Hence, $Tx\in T\big[\Rkone(\Alg(\fL_1))x\big]\subseteq[\Rkone(\pS)x]$ for every $x\in\eX$.
Similarly, if $\pS$ is a left $\Alg(\fL_2)$-module, then $FT\in\pS$ has rank at most $1$ for every $F\in\Rkone(\Alg(\fL_2))$, that
is, $FT\in\Rkone(\pS)$, which gives $Tx\in\big[\Rkone(\Alg(\fL_2))Tx\big]\subseteq[\Rkone(\pS)x]$ for every $x\in\eX$.
In both cases, $T\in\Refl(\Rkone(\pS))$. Since $T\in\pS$ is arbitrary, $\pS\subseteq\Refl(\Rkone(\pS))$. The opposite inclusion
$\Refl(\Rkone(\pS))\subseteq\pS$ holds, because $\pS$ is reflexive. The rest follows from
Theorem~\ref{thm:rank-one-sot-dense-strongly-reflexive}.
\end{proof}

Since completely distributive subspace lattices are reflexive (see \cite{Lon1}), \eqref{eq:modules} shows that $\pS$ is a right $\Alg(\fL_1)$-module if and 
only if $\fR_\pS\subseteq\fL_1$, and a left $\Alg(\fL_2)$-module if and only if $\fL_\pS\subseteq\fL_2$. Hence, 
Corollary~\ref{cor:right-module-cd} applies whenever $\fR_\pS$ or $\fL_\pS$ is contained in a completely distributive subspace lattice.

\begin{corollary} \label{cor:longstaff}
Let $\pS=\Refl(\Rkone(\pS))$ and assume that, for every non-zero $y\in\eX^{\vee}$, the family $\fR_{\pS}^{[y]}$ has a least element. 
Then $\eK_{*}=\eK$ for every $\eK\in\fR_\pS$. In particular, if $\fL$ is a reflexive subspace lattice such that 
$\Alg(\fL)=\Refl(\Rkone(\Alg(\fL)))$, then $\fL$ is strongly reflexive, and therefore completely distributive.
\end{corollary}

\begin{proof}
By Lemma~\ref{lem:sharp-star} and Theorem~\ref{thm:rank-one-sot-dense-strongly-reflexive}, 
$\eK\subseteq\eK_{*}=\eK^{\sharp}=\eK$. For the second assertion, recall that $\fR_\pS=\fL$ and $\phi_\pS=\iota$ for $\pS=\Alg(\fL)$, 
and that every family $\fR_{\pS}^{[y]}$ has a least element in this case. A subspace lattice is strongly reflexive if and only if it is 
completely distributive, by \cite[Theorem 5.2]{Lon1}.
\end{proof}

For Hilbert spaces, the second assertion of Corollary~\ref{cor:longstaff} with the stronger hypothesis
$\Alg(\fL)=[\![\Rkone(\Alg(\fL))]\!]$ is \cite[Theorem 3.1]{Lon2}. The following example shows that the least-element hypothesis of 
Corollary~\ref{cor:longstaff} is not necessary for the conclusion $\eK_{*}=\eK$.

\begin{example}[Continuation of Example~\ref{ex:pendulum-up-down}] \label{ex:pendulum-up-down-cont}
Let $\pS$ be as in Example~\ref{ex:pendulum-up-down}. By \eqref{eq:example-V-minus}, $(\eN_1)_{-}=\eM_2$,
$(\eN_2)_{-}=\eM_1$ and $\eY_{-}=\eM_1\vee\eM_2$. Since $\eM$ in \eqref{eq:U-star} may run over $\fR_\pS$ only, we obtain
\begin{align*}
&\{0\}_{*}=\eM_2\wedge\eM_1\wedge(\eM_1\vee\eM_2)=\{0\},&& (\eM_1)_{*}=\eM_1\wedge(\eM_1\vee\eM_2)=\eM_1,\\
&(\eM_2)_{*}=\eM_2\wedge(\eM_1\vee\eM_2)=\eM_2,&& \eX_{*}=\bigwedge\emptyset=\eX.
\end{align*}
By Lemma~\ref{lem:sharp-star}, $\eM=\eM^{\sharp}=\eM_{*}$ for every $\eM\in\fR_\pS$. In particular, $(\fR_\pS,\phi_\pS)$ is
strongly reflexive. This also follows from Corollary~\ref{cor:rank-one-sot-dense}. However, if
$\eN_1\wedge\eN_2\ne\{0\}$ and $y$ is a non-zero vector in this subspace, then $\fR_{\pS}^{[y]}=\{\eM_1,\eM_2,\eX\}$ does
not have a least element.\qed
\end{example}

In Example~\ref{ex:pendulum-up-down-cont}, $\eK^{\sharp}=\eK_{*}$ for every $\eK\in\fR_\pS$. The next example shows that the
inclusion $\eK^{\sharp}\subseteq\eK_{*}$ of Lemma~\ref{lem:sharp-star} can be proper. It also shows that
$(\fR_\pS,\phi_\pS)$ can be strongly reflexive although $\fR_\pS$ is not distributive. Hence, \cite[Theorem 5.2]{Lon1}
does not extend to regular subspace systems.

\begin{example} \label{ex:M3-general}
Let $\eM_1,\eM_2,\eM_3\in\fC(\eX)$ be non-zero subspaces such that $\eM_i\wedge\eM_j=\{0\}$ and
$\eM_i\vee\eM_j=\eX$ for $i\ne j$. Similarly, let $\eN_1,\eN_2,\eN_3\in\fC(\eY)$ be subspaces such that
$\eN_i\vee\eN_j=\eY$ for $i\ne j$ and $\eN_1\wedge\eN_2\wedge\eN_3=\{0\}$. Denote $\eP_k=\eN_i\wedge\eN_j$ for
$\{i,j,k\}=\{1,2,3\}$ and assume that
\begin{equation} \label{eq:M3-general-hyp}
\eP_k\ne\{0\}\qquad\text{and}\qquad \eN_i=\eP_j\vee\eP_k\qquad (\{i,j,k\}=\{1,2,3\}).
\end{equation}
Let $\fM=\{\eM_1,\eM_2,\eM_3\}$, let $\phi(\eM_i)=\eN_i$ $(i=1,2,3)$ and let $\pS=\Mod(\fM,\phi)$. In what follows,
$\{i,j,k\}=\{1,2,3\}$.

{\em Rank-one operators.} We claim that a non-zero $y\otimes\xi$ belongs to $\pS$ if and only if $y\in\eP_j$ and
$\xi\in\eM_{j}^{\perp}$ for some $j$. Assume that $y\in\eP_j$ and $\xi\in\eM_{j}^{\perp}$. Then $y\otimes\xi$ annihilates
$\eM_j$ and maps $\eM_i$ and $\eM_k$ into $[y]\subseteq\eN_i\wedge\eN_k$. Hence, $y\otimes\xi\in\pS$. To prove the opposite
implication, assume that $y\otimes\xi\in\pS$. If $\xi$ does not annihilate $\eM_i$, then $y\in\eN_i$. Since $y\ne0$ and
$\eN_1\wedge\eN_2\wedge\eN_3=\{0\}$, the functional $\xi$ annihilates at least one $\eM_j$. On the other hand, it annihilates at 
most one, because $(\eM_i\vee\eM_j)^{\perp}=\{0\}$ for $i\ne j$. If $\xi\in\eM_j^{\perp}$, then $\xi$ does not annihilate $\eM_i$ and
$\eM_k$, which gives $y\in\eN_i\wedge\eN_k=\eP_j$.

{\em The regular subspace system.} As in Example~\ref{ex:pendulum-up-down}, it follows that $\eP_k\subseteq\eK^{\vee}$
whenever $\eK\not\subseteq\eM_k$. Hence, by \eqref{eq:M3-general-hyp}, $\eK^{\vee}=\eN_i$ if $\{0\}\ne\eK\subseteq\eM_i$, and
$\eK^{\vee}=\eY$ if $\eK\not\subseteq\eM_i$ for $i=1,2,3$. Moreover, $\eN_i^{\wedge}=\eM_i$. Indeed,
$\eM_i\subseteq\eM_i^{\vee\wedge}=\eN_i^{\wedge}$. If $x\notin\eM_i$, choose $\xi\in\eM_i^{\perp}$ such that
$\langle x,\xi\rangle=1$ and a non-zero $y\in\eP_i$. Then $y\otimes\xi\in\pS$ and $(y\otimes\xi)x=y\notin\eN_i$, because
$\eP_i\wedge\eN_i=\{0\}$. Hence, $x\notin\eN_i^{\wedge}$. Similarly, $\{0\}^{\wedge}=\{0\}$. By
\eqref{eq:fixed-points-images},
$$\fR_\pS=\{\{0\},\eM_1,\eM_2,\eM_3,\eX\},\qquad \fL_\pS=\{\{0\},\eN_1,\eN_2,\eN_3,\eY\},\qquad
\phi_\pS(\eM_i)=\eN_i .$$

{\em Strong reflexivity.} Every non-zero $y\in\eY$ lies in at most two of the subspaces $\eN_i$. By \eqref{eq:V-minus},
$[y]_{-}=\eM_i$ if $y\in\eP_i$, and $[y]_{-}=\eX$ if $y\notin\eP_1\cup\eP_2\cup\eP_3$, because $\eM_i\vee\eM_j=\eX$.
Since the non-zero vectors of $\eP_i$ are not in $\eN_i$, we have $\eM_{i}^{\sharp}=\bigwedge\{[y]_{-};\;y\notin\eN_i\}=\eM_i$, 
by Lemma~\ref{lem:sharp-one-dimensional}. Clearly, $\{0\}^{\sharp}=\{0\}$ and $\eX^{\sharp}=\eX$. Thus, $(\fR_\pS,\phi_\pS)$ is
strongly reflexive. On the other hand, $\fR_\pS$ is not distributive, because $\eM_1\wedge(\eM_2\sqcup\eM_3)=\eM_1$ and
$(\eM_1\wedge\eM_2)\sqcup(\eM_1\wedge\eM_3)=\{0\}$. Moreover, $(\eN_j)_{-}=\eM_i\vee\eM_k=\eX$, because $\eN_j$ contains
$\eP_i$ and $\eP_k$, and therefore $\eN_j\not\subseteq\eN_i$ and $\eN_j\not\subseteq\eN_k$. Since $\eY_{-}=\eX$, we obtain
$(\eM_i)_{*}=\eX\ne\eM_i$. In fact, $\pS=\Refl(\Rkone(\pS))$. Indeed, let $x\in\eX$ be non-zero. Since $\eM_i\wedge\eM_j=\{0\}$ for 
$i\ne j$, there exists $l\in\{1,2,3\}$ such that $x\notin\eM_l$. For such $l$, there exists $\xi\in\eM_l^{\perp}$ such that 
$\langle x,\xi\rangle=1$, and $y\otimes\xi\in\pS$ for every $y\in\eP_l$. Hence, $\eP_l\subseteq[\Rkone(\pS)x]$. If $x\in\eM_i$, then 
$x\notin\eM_j\cup\eM_k$, and therefore $\eN_i=\eP_j\vee\eP_k\subseteq[\Rkone(\pS)x]$. In the remaining case, 
$x\notin\eM_1\cup\eM_2\cup\eM_3$, and $[\Rkone(\pS)x]$ contains $\eN_1\vee\eN_2=\eY$. Since $T\eM_i\subseteq\eN_i$ for every 
$T\in\pS$, it follows that $\pS\subseteq\Refl(\Rkone(\pS))$. The opposite inclusion holds, because $\pS$ is reflexive.\qed
\end{example}

We conclude this section with operators of finite rank. By a theorem of Ringrose (see \cite[Theorem 5.1]{Lon2}), every operator of finite 
rank in a nest algebra on a Hilbert space is a finite sum of rank-one operators from the algebra. It was shown in \cite{Erd1968} that an 
operator of rank $n$ is a sum of $n$ such operators. Erdos and Power \cite[Lemma 1.2]{EP} extended this to weakly closed bimodules 
of nest algebras on Hilbert spaces, and Li and Lu \cite{LiLu} to weakly closed Jordan ideals of nest algebras on Banach spaces. For an 
arbitrary subspace system $(\fM,\phi)$, we characterize the operators of rank $n$ in $\Mod(\fM,\phi)$ which are sums of $n$ rank-one 
operators from $\Mod(\fM,\phi)$. The following theorem was motivated by \cite[Theorem 3.1]{LiLu}.

\begin{theorem} \label{thm:finite-rank-decomposition}
Let $(\fM,\phi)$ be a subspace system and let $\pS=\Mod(\fM,\phi)$. An operator $R\in\pS$ of rank $n\in\bN$ is a sum of $n$ 
rank-one operators in $\pS$ if and only if there exists a basis $(f_1,\dots,f_n)$ of $\ran(R)$ such that 
$R\eM\subseteq\Span\{f_i;\; f_i\in\phi(\eM)\}$ for every $\eM\in\fM$.
\end{theorem}

\begin{proof}
Assume that $R=\sum_{i=1}^{n}f_i\otimes\xi_i$, where $f_i\otimes\xi_i\in\pS$ are rank-one operators. Since
$\ran(R)\subseteq\Span\{f_1,\dots,f_n\}$ and $\Dim\ran(R)=n$, the vectors $f_1,\dots,f_n$ form a basis of $\ran(R)$. Let
$\eM\in\fM$ and let $x\in\eM$ be arbitrary. If $\langle x,\xi_i\rangle\ne0$, then $f_i\in(f_i\otimes\xi_i)\eM\subseteq\phi(\eM)$. Hence,
$Rx=\sum_{i=1}^{n}\langle x,\xi_i\rangle f_i\in\Span\{f_i;\;f_i\in\phi(\eM)\}$. Thus, the basis $(f_1,\dots,f_n)$ of $\ran(R)$ has the
required property.

To prove the opposite implication, assume that such a basis $(f_1,\dots,f_n)$ of $\ran(R)$ exists. By the Hahn--Banach theorem,
there exist $\eta_1,\dots,\eta_n\in\eY^*$ such that $\langle f_i,\eta_i\rangle=1$ for $1\le i\le n$ and $\langle f_i,\eta_j\rangle=0$ for
$1\le i\ne j\le n$. For each $i=1,\ldots,n$, let $\xi_i\in\eX^*$ be given by $\langle x,\xi_i\rangle=\langle Rx,\eta_i\rangle$ $(x\in\eX)$. 
Since $Rx\in\ran(R)$, we have $Rx=\sum_{i=1}^n\langle Rx,\eta_i\rangle f_i$ for every $x\in\eX$, that is, 
$R=\sum_{i=1}^{n}f_i\otimes\xi_i$. Each functional $\xi_i$ is non-zero, because $f_i\in\ran(R)$ and therefore $f_i=Rx_i$ for some
vector $x_i\in\eX$, which gives $\langle x_i,\xi_i\rangle=\langle f_i,\eta_i\rangle=1$. Hence, $f_i\otimes\xi_i$ is a rank-one operator. If 
$\eM\in\fM$ and $x\in\eM$, then, by the assumption, $Rx$ is a linear combination of those $f_j$ which belong to $\phi(\eM)$. It
follows that $\langle x,\xi_i\rangle=\langle Rx,\eta_i\rangle=0$ whenever $f_i\notin\phi(\eM)$. Thus, 
$(f_i\otimes\xi_i)\eM\subseteq[f_i]\subseteq\phi(\eM)$ if $f_i\in\phi(\eM)$, and $(f_i\otimes\xi_i)\eM=\{0\}$ if $f_i\notin\phi(\eM)$. 
This shows that each rank-one operator $f_i\otimes\xi_i$ belongs to $\pS$.
\end{proof}

Since $R\eM\subseteq\phi(\eM)\wedge\ran(R)$ for every $\eM\in\fM$, the condition of Theorem~\ref{thm:finite-rank-decomposition}
holds whenever all subspaces $\phi(\eM)\wedge\ran(R)$ $(\eM\in\fM)$ are spanned by subsets of a single basis of $\ran(R)$.

\begin{corollary} \label{cor:finite-rank-chain}
If $(\fM,\phi)$ is a subspace system such that either $\phi(\fM)$ is totally ordered by inclusion or $\fM$ consists of two subspaces,
then every operator $R\in\Mod(\fM,\phi)$ of rank $n\in\bN$ is a sum of $n$ rank-one operators in $\Mod(\fM,\phi)$. 
\end{corollary}

\begin{proof}
Denote $\pS=\Mod(\fM,\phi)$. Let $R\in\pS$ be an operator of rank $n$. As noted after Theorem~\ref{thm:finite-rank-decomposition}, 
it is enough to find a basis $(f_1,\dots,f_n)$ of $\ran(R)$ such that every subspace $\phi(\eM)\wedge\ran(R)$ $(\eM\in\fM)$ is spanned 
by a subset of $\{f_1,\dots,f_n\}$.

Assume first that $\phi(\fM)$ is totally ordered. Then the subspaces $\phi(\eM)\wedge\ran(R)$ $(\eM\in\fM)$ form a chain
in the $n$-dimensional space $\ran(R)$. Hence, there exist only finitely many of them, say
$\eL_1\subsetneq\eL_2\subsetneq\cdots\subsetneq\eL_k$. Extending a basis of $ \eL_1$ successively to bases of
$\eL_2,\dots,\eL_k$ and $\ran(R)$, we obtain a basis with the required property.

Now, consider the case $\fM=\{\eM_1,\eM_2\}$. Put $\eL_i=\phi(\eM_i)\wedge\ran(R)$ $(i=1,2)$. Choose a basis of
$\eL_1\wedge\eL_2$ and extend it to bases of $\eL_1$ and $\eL_2$. Together they form a basis of $\eL_1+\eL_2$. Extending it to a 
basis of $\ran(R)$, we obtain a basis with the required property.
\end{proof}

In the following example, we show that the assumption of Corollary~\ref{cor:finite-rank-chain} cannot be omitted.

\begin{example} \label{ex:rank-two}
Let $u_1,u_2\in\eX$ and $v_1,v_2,v_3\in\eY$ be linearly independent vectors. Let $\eM_1=[u_1]$, $\eM_2=[u_2]$,
$\eM_3=[u_1+u_2]$, and let $\eN_1=\Span\{v_2,v_3\}$, $\eN_2=\Span\{v_1,v_3\}$, $\eN_3=\Span\{v_1,v_2\}$. Put
$\fM=\{\eM_1,\eM_2,\eM_3\}$, $\phi(\eM_i)=\eN_i$ $(i=1,2,3)$ and $\pS=\Mod(\fM,\phi)$. By the Hahn--Banach theorem, there
exist $\zeta_1,\zeta_2\in\eX^*$ such that $\langle u_i,\zeta_i\rangle=1$ for $1\le i\le 2$ and $\langle u_i,\zeta_j\rangle=0$ for 
$1\le i\ne j\le 2$.
Let $R=v_1\otimes\zeta_2+v_2\otimes\zeta_1+v_3\otimes(\zeta_1-\zeta_2)$.
It is easy to see that the three rank-one operators on the right-hand side belong to $\pS$. Hence, $R\in\pS$. Since
$R=(v_2+v_3)\otimes\zeta_1+(v_1-v_3)\otimes\zeta_2$, the operator $R$ has rank $2$ and
$\ran(R)=\Span\{v_2+v_3,v_1-v_3\}$. A short computation gives $\eN_1\wedge\ran(R)=[v_2+v_3]=R\eM_1$, 
$\eN_2\wedge\ran(R)=[v_1-v_3]=R\eM_2$, and $\eN_3\wedge\ran(R)=[v_1+v_2]=R\eM_3$.
Assume that $(f_1,f_2)$ is a basis of $\ran(R)$ which satisfies the condition of
Theorem~\ref{thm:finite-rank-decomposition}. For every $1\le i\le 3$, the subspace $R\eM_i$ is non-trivial. Hence, at
least one of the vectors $f_1,f_2$ belongs to $\eN_i\wedge\ran(R)=R\eM_i$. This is impossible, because the lines
$R\eM_1$, $R\eM_2$ and $R\eM_3$ are distinct. Thus, $R$ is not a sum of two rank-one operators in $\pS$, although it
is a sum of three.\qed
\end{example}

If $\fN$ is a nest, that is, a totally ordered subspace lattice, then Corollary~\ref{cor:finite-rank-chain} applies to
$\Mod(\fN,\tau)$ for every mapping $\tau\colon\fN\to\fN$. By \cite[Theorem 2.1]{LiLu}, every weakly closed Jordan ideal of
a nest algebra on a Banach space is of this form. Hence, Corollary~\ref{cor:finite-rank-chain} contains
\cite[Theorem 3.1]{LiLu} and, for Hilbert spaces, the results of \cite{Erd1968} and \cite{EP}. Similarly, it contains
\cite[Theorem 2.10]{DO} for bimodules of nest algebras on Banach spaces.

\subsection*{Acknowledgements}
The first author was supported by the Slovenian Research and Innovation Agency program P2-0268.\\ The second author was supported by a Calouste Gulbenkian Foundation grant under the {\sl Novos Talentos} programme.\\ The third author was  funded by FCT/Portugal and the Recovery and Resilience Plan (PRR) through
projects UID/04459/2025 (DOI: 10.54499/UID/04459/2025) and UID/PRR/04459/2025
(DOI:10.54499/UID/PRR/04459/2025).

\subsection*{Data availability}
No data were used for the research described in the article.

\subsection*{Declaration of competing interest}
The authors declare that they have no known competing financial interests or personal relationships that could have
appeared to influence the work reported in this paper.

\subsection*{Declaration of generative AI and AI-assisted technologies in the manuscript preparation process}
During the preparation of this work, the authors used Claude (Anthropic) to assist with literature search, checking proofs 
and computations, suggesting arguments and examples, and language editing. After using this tool, the authors reviewed, 
verified, and edited the content as needed and take full responsibility for the content of the published article.

\end{document}